\documentclass[11pt]{amsart}
\usepackage[margin=1in]{geometry}
\usepackage{amsmath,amssymb,amsthm,mathtools}
\usepackage{booktabs}
\usepackage[colorlinks=true,linkcolor=blue,citecolor=blue,urlcolor=blue]{hyperref}

\newtheorem{theorem}{Theorem}[section]
\newtheorem{lemma}[theorem]{Lemma}
\newtheorem{proposition}[theorem]{Proposition}
\newtheorem{corollary}[theorem]{Corollary}
\theoremstyle{definition}
\newtheorem{definition}[theorem]{Definition}
\theoremstyle{remark}
\newtheorem{remark}[theorem]{Remark}
\numberwithin{equation}{section}

\newcommand{\C}{\mathbb{C}}
\newcommand{\g}{\mathfrak{g}}
\newcommand{\nn}{\mathfrak{n}_{n,1}}
\newcommand{\QQ}{\mathfrak{Q}_{2n}}
\newcommand{\sone}{\mathfrak{s}^{1}_{n,1}}
\newcommand{\stwo}{\mathfrak{s}^{2}_{n,1}}
\newcommand{\sthree}{\mathfrak{s}^{3}_{n,1}}
\newcommand{\sfour}{\mathfrak{s}^{4}_{n,1}}
\newcommand{\snt}{\mathfrak{s}_{n,2}}
\newcommand{\rr}{\mathfrak{r}_{2n+1}}
\newcommand{\rrr}{\mathfrak{r}_{2n+2}}
\DeclareMathOperator{\Der}{Der}
\DeclareMathOperator{\ad}{ad}
\DeclareMathOperator{\Aut}{Aut}
\DeclareMathOperator{\End}{End}
\DeclareMathOperator{\id}{id}
\DeclareMathOperator{\spn}{span}

\begin{document}

\title[CPA structures on solvable Lie algebras with filiform nilradical]{Commutative post-Lie algebra structures on solvable Lie algebras with naturally graded filiform nilradical}

\author{Zohida Raxmatova}
\address{New Uzbekistan University; Tashkent, Uzbekistan}
\email{rahmatovazohida04@gmail.com}


\begin{abstract}
We study commutative post-Lie algebra structures (CPA structures) on complex solvable Lie
algebras whose nilradicals are naturally graded filiform Lie algebras of two types. We consider
nine families of such algebras and determine their full derivation algebras through explicit
computations. Using these results, we classify all CPA structures on each family and describe
their isomorphism classes. In most cases, the structures form a one-parameter family and take
values in the centre of the nilradical. We also identify exceptional cases that admit larger
families of CPA structures, including non-nilpotent structures. Finally, we show that each
algebra of these families has finitely many isomorphism classes of CPA structures and determine
their numbers.
\end{abstract}

\maketitle
\section{Introduction}

Post-Lie algebras were introduced by Vallette \cite{Val} in his study of Koszul operads related
to partition posets. Independently, they appeared in the work of Munthe-Kaas and Lundervold
\cite{MKL} on Lie--Butcher series and numerical integration on manifolds, where the post-Lie
product encodes the flat connection with constant torsion that is canonically attached to a Lie
group. A post-Lie algebra structure on a pair of Lie algebras $(\g,\mathfrak{n})$ on the same
vector space consists of a bilinear product which intertwines the two brackets (Definition~\ref{def:postlie});
when the bracket of $\mathfrak{n}$ vanishes one recovers the classical notion of a pre-Lie
(left-symmetric) algebra structure on $\g$ \cite{Bur06}. Post-Lie algebras are closely related to
Rota--Baxter operators of weight one and to the classical Yang--Baxter equation \cite{BGN}, to
enveloping algebras and Hopf algebras \cite{ELM}, and to simply transitive nil-affine actions of
Lie groups \cite{BDV}.

In a series of papers, Burde, Dekimpe, Moens and their coauthors developed a structure theory of
post-Lie algebra structures on pairs of Lie algebras \cite{BD13,BD16,BDV}. An important special
case, introduced by Burde and Moens \cite{BM}, is that of a \emph{commutative post-Lie algebra
structure} (CPA structure) on a single Lie algebra $\g$: this is a commutative product $x\cdot y$
on $\g$ such that every left multiplication is a derivation of $\g$ and the left multiplications
satisfy $[x,y]\cdot z=x\cdot(y\cdot z)-y\cdot(x\cdot z)$. Every Lie algebra carries the trivial CPA
structure $x\cdot y=0$, and the basic question is to understand when nontrivial structures exist
and to describe all of them. Burde and Moens proved that every CPA structure on a complex
semisimple Lie algebra is trivial \cite{BM}, and studied CPA structures on nilpotent and solvable
Lie algebras, where nontrivial structures appear naturally; see also \cite{BDM} for the
connection with systems of linear equations on nilpotent Lie algebras. Post-Lie and commutative
post-Lie structures have also been determined for many concrete Lie algebras, for example for
$\mathfrak{sl}(2,\C)$ \cite{PLBG}, for the Witt algebra \cite{Tang} and for the planar Galilean
conformal algebra \cite{TZ}.

Since the semisimple case is rigid, it is natural to turn to solvable Lie algebras. The
classification of all solvable Lie algebras is out of reach, but there is a well-developed theory
of solvable Lie algebras with a prescribed nilradical, going back to Mubarakzjanov \cite{Mub} and
developed systematically by Winternitz and collaborators \cite{NW,TW,SW05,SWbook}. A solvable
Lie algebra $R$ with nilradical $N$ decomposes as a vector space as $R=N\oplus Q$, where $Q$ acts
on $N$ by nil-independent derivations, and $\dim Q\le\dim N/[N,N]$. Among nilpotent Lie algebras,
the \emph{filiform} ones, introduced by Vergne \cite{Ver}, have the largest possible nilindex.
Vergne showed that, up to isomorphism, there are exactly two naturally graded filiform Lie
algebras: the algebra $\nn$, which exists in every dimension $n$, and the algebra $\QQ$, which
exists only in even dimension \cite{Ver,GK}. Since $\dim N/[N,N]=2$ in both cases, the solvable
Lie algebras with one of these nilradicals have dimension $\dim N+1$ or $\dim N+2$. They were
classified by \v{S}nobl and Winternitz for $\nn$ \cite{SW05} and by Ancochea Berm\'udez,
Campoamor-Stursberg and Garc\'{\i}a Vergnolle for $\QQ$ \cite{ACG}. These nine families of
solvable Lie algebras form a natural test class: they are small enough to allow explicit
computations in arbitrary dimension, but rich enough to exhibit a variety of phenomena
(diagonalizable and non-diagonalizable actions of the torus, special parameter values, nontrivial
centres, outer derivations).

The purpose of the present paper is to describe completely the CPA structures on all solvable
Lie algebras with nilradical $\nn$ or $\QQ$. The left multiplications of a CPA structure are
derivations, so the derivation algebra is the main technical tool. Our contributions are as
follows.
\begin{enumerate}
\item We compute the derivation algebras $\Der(\nn)$ and $\Der(\QQ)$ by the coordinate method: we
write the images of the generators $e_1,e_2$ with unknown coefficients, apply the derivation
identity to all pairs of basis vectors and compare coefficients (Lemmas~\ref{lem:der-nn} and
\ref{lem:der-Q}).
\item By the same method, for each of the nine families we determine $\Der(R)$ explicitly, with all
intermediate computations and all special values of the parameters
(Theorems~\ref{thm:der-s1}--\ref{thm:der-r3} and Proposition~\ref{prop:complete}).
\item We determine all CPA structures on every algebra of the nine families
(Theorems~\ref{thm:cpa-s1}--\ref{thm:cpa-r3}, together with Theorems~\ref{thm:sn2} and
\ref{thm:r22} from \cite{RA}). Generically the CPA structures form a one-parameter family
supported on the torus. Two kinds of exceptional behaviour occur: on $\rr(0)$ there is a
two-parameter family, and on $\sfour(\alpha)$ (which contains $\stwo$ as the case $\alpha=0$)
there are two families, one of which consists of non-nilpotent CPA structures.
\item We classify all CPA structures up to isomorphism (Theorems~\ref{thm:iso-r0} and
\ref{thm:iso-s4} and Corollary~\ref{cor:iso-generic}). In every case the number of isomorphism
classes is finite.
\end{enumerate}

The paper is organized as follows. In Section~\ref{sec:prelim} we recall the definitions and the
known results needed later, including the classification lists of the solvable Lie algebras under
consideration and some general facts on CPA structures. Section~\ref{sec:der} is devoted to
derivations. In Section~\ref{sec:cpa} we determine the CPA structures, and in
Section~\ref{sec:iso} we classify them up to isomorphism. Section~\ref{sec:concl} summarizes the
results.

Throughout, all vector spaces and algebras are finite-dimensional over the field $\C$ of complex
numbers. For a Lie algebra $\g$ we write $\ad_y(z)=[y,z]$, $Z(\g)$ for the centre and $\Der(\g)$
for the derivation algebra.

\section{Preliminaries}\label{sec:prelim}

\subsection{Post-Lie and commutative post-Lie algebras}

\begin{definition}[\cite{Val,BD13}]\label{def:postlie}
A \emph{post-Lie algebra structure} on a pair of Lie algebras $(\g,\mathfrak{n})$ with the same
underlying vector space $V$ and brackets $[\ ,\ ]$ and $\{\ ,\ \}$, respectively, is a bilinear
product $x\cdot y$ on $V$ such that, for all $x,y,z\in V$,
\begin{align*}
x\cdot y-y\cdot x&=[x,y]-\{x,y\},\\
[x,y]\cdot z&=x\cdot(y\cdot z)-y\cdot(x\cdot z),\\
x\cdot\{y,z\}&=\{x\cdot y,z\}+\{y,x\cdot z\}.
\end{align*}
\end{definition}

If the product is commutative, the first identity forces $\{\ ,\ \}=[\ ,\ ]$. This leads to the
following notion.

\begin{definition}[\cite{BM}]\label{def:cpa}
Let $\g$ be a Lie algebra. A \emph{commutative post-Lie algebra structure}, or \emph{CPA
structure}, on $\g$ is a bilinear product $x\cdot y$ on $\g$ such that for all $x,y,z\in\g$
\begin{align}
x\cdot y&=y\cdot x,\label{eq:comm}\\
[x,y]\cdot z&=x\cdot(y\cdot z)-y\cdot(x\cdot z),\label{eq:post}\\
x\cdot[y,z]&=[x\cdot y,z]+[y,x\cdot z].\label{eq:der}
\end{align}
The CPA structure $x\cdot y=0$ is called \emph{trivial}. Two CPA structures $\cdot$ and $\cdot'$
on $\g$ are \emph{isomorphic} if there is a Lie algebra automorphism $\psi\in\Aut(\g)$ such that
$\psi(x\cdot y)=\psi(x)\cdot'\psi(y)$ for all $x,y\in\g$.
\end{definition}

If $\g$ is abelian, a CPA structure on $\g$ is the same as a commutative associative product. For
a CPA structure we denote by $L_x\colon\g\to\g$, $L_x(y)=x\cdot y$, the left multiplication
operators. The following reformulation is immediate from the definition and is used throughout
the paper.

\begin{lemma}\label{lem:L}
A bilinear product $x\cdot y$ on a Lie algebra $\g$ is a CPA structure if and only if the linear
map $L\colon\g\to\End(\g)$, $x\mapsto L_x$, satisfies
\begin{enumerate}
\item[(i)] $L_x\in\Der(\g)$ for every $x\in\g$;
\item[(ii)] $L_x(y)=L_y(x)$ for all $x,y\in\g$;
\item[(iii)] $L_{[x,y]}=[L_x,L_y]$ for all $x,y\in\g$, that is, $L\colon\g\to\Der(\g)$ is a
homomorphism of Lie algebras.
\end{enumerate}
If $\psi\in\Aut(\g)$ and $x\cdot y$ is a CPA structure, then
$x\cdot_\psi y:=\psi(\psi^{-1}(x)\cdot\psi^{-1}(y))$ is a CPA structure isomorphic to $x\cdot y$,
with left multiplications $L^\psi_x=\psi\circ L_{\psi^{-1}(x)}\circ\psi^{-1}$. Every CPA structure
isomorphic to $x\cdot y$ is of this form.
\end{lemma}

\begin{proof}
Conditions (i), (ii) and (iii) are \eqref{eq:der}, \eqref{eq:comm} and \eqref{eq:post},
respectively, written in terms of $L$. The remaining statements are direct verifications.
\end{proof}

The following construction principle, which is a slight variation of an observation of Burde and
Moens \cite{BM}, produces many CPA structures.

\begin{proposition}\label{prop:phi}
Let $\g$ be a Lie algebra and let $\varphi\colon\g\to\g$ be a linear map such that, for all
$x,y\in\g$,
\[
[\varphi(x),y]=[\varphi(y),x]\qquad\text{and}\qquad\varphi([x,y])-[\varphi(x),\varphi(y)]\in Z(\g).
\]
Then $x\cdot y:=[\varphi(x),y]$ is a CPA structure on $\g$, with $L_x=\ad_{\varphi(x)}$. If
$\psi\in\Aut(\g)$, then the isomorphic structure $x\cdot_\psi y$ of Lemma~\ref{lem:L} is given by
$x\cdot_\psi y=[\psi\varphi\psi^{-1}(x),y]$.
\end{proposition}

\begin{proof}
Commutativity is the first hypothesis, and $L_x=\ad_{\varphi(x)}$ is a derivation by the Jacobi
identity. Since $\ad\colon\g\to\Der(\g)$ is a homomorphism with kernel $Z(\g)$, the second
hypothesis gives $L_{[x,y]}=\ad_{\varphi([x,y])}=\ad_{[\varphi(x),\varphi(y)]}=[L_x,L_y]$. The
first claim follows from Lemma~\ref{lem:L}. For the second one,
$\psi([\varphi\psi^{-1}(x),\psi^{-1}(y)])=[\psi\varphi\psi^{-1}(x),y]$.
\end{proof}

\begin{corollary}\label{cor:av}
Let $\g=\mathfrak{a}\oplus\mathfrak{v}$ \textup{(}direct sum of vector spaces\textup{)}, where
$\mathfrak{a}$ is an abelian subalgebra and $\mathfrak{v}$ is an abelian ideal. For $x\in\g$ write
$x=x_{\mathfrak{a}}+x_{\mathfrak{v}}$. Then
\[
x\cdot y:=[x_{\mathfrak{a}},y_{\mathfrak{v}}]+[y_{\mathfrak{a}},x_{\mathfrak{v}}]
\]
is a CPA structure on $\g$.
\end{corollary}

\begin{proof}
Apply Proposition~\ref{prop:phi} to $\varphi(x)=x_{\mathfrak{a}}-x_{\mathfrak{v}}$. Indeed,
$[\varphi(x),y]=[x_{\mathfrak{a}},y_{\mathfrak{v}}]-[x_{\mathfrak{v}},y_{\mathfrak{a}}]$ is
symmetric in $x$ and $y$. Moreover $[\g,\g]\subseteq\mathfrak{v}$, so
$\varphi([x,y])=-[x,y]=-[x_{\mathfrak{a}},y_{\mathfrak{v}}]-[x_{\mathfrak{v}},y_{\mathfrak{a}}]
=[\varphi(x),\varphi(y)]$.
\end{proof}

\begin{remark}\label{rem:lean}
The proofs of Proposition~\ref{prop:phi} (identities \eqref{eq:comm}--\eqref{eq:der}) and of
Corollary~\ref{cor:av} have been checked formally in the proof assistant Lean~4 (core library, no
additional axioms), for an arbitrary Lie ring; the source file is available as supplementary
material. The simplest example of Corollary~\ref{cor:av} is the two-dimensional non-abelian Lie
algebra $[e,x]=e$, with $\mathfrak{a}=\C x$ and $\mathfrak{v}=\C e$; it carries the non-nilpotent
CPA structure $x\cdot e=e\cdot x=-e$.
\end{remark}

\subsection{Derivations of solvable Lie algebras}
We shall use the following classical fact; see \cite[Chapter~III]{Jac}.

\begin{proposition}\label{prop:nilrad}
Let $R$ be a solvable Lie algebra over a field of characteristic zero and let $N$ be its
nilradical. Then $D(R)\subseteq N$ for every $D\in\Der(R)$.
\end{proposition}

In particular, for every CPA structure on a solvable Lie algebra $R$ we have $R\cdot R\subseteq N$.

\begin{lemma}\label{lem:triang}
Let $\g$ be a Lie algebra with an ordered basis $b_1,\dots,b_m$ such that every derivation $D$ of
$\g$ satisfies $D(b_k)\in\spn\{b_k,b_{k+1},\dots,b_m\}$ for all $k$. Let $\delta_k(D)$ denote the
coefficient of $b_k$ in $D(b_k)$. Then each $\delta_k\colon\Der(\g)\to\C$ is a homomorphism of Lie
algebras onto the abelian Lie algebra $\C$ or zero. Consequently, for every CPA structure on $\g$
we have $\delta_k(L_y)=0$ for all $y\in[\g,\g]$ and all $k$.
\end{lemma}

\begin{proof}
In the given basis all derivations are represented by lower triangular matrices, and the diagonal
of the commutator of two lower triangular matrices is zero. Hence $\delta_k([D,D'])=0$. By
Lemma~\ref{lem:L}(iii), $\delta_k\circ L$ is a Lie homomorphism $\g\to\C$, so it vanishes on
$[\g,\g]$.
\end{proof}

We shall also use repeatedly the identity $[D,\ad_y]=\ad_{D(y)}$, valid for all $D\in\Der(\g)$ and
$y\in\g$.

\subsection{Naturally graded filiform Lie algebras and their solvable extensions}
A nilpotent Lie algebra $N$ of dimension $m$ is \emph{filiform} if $\dim N^k=m-k$ for $2\le k\le m$,
where $N^1=N$ and $N^{k+1}=[N^k,N]$. Filiform Lie algebras carry a natural filtration, and $N$ is
called \emph{naturally graded} if it is isomorphic to the associated graded Lie algebra.

\begin{theorem}[Vergne \cite{Ver}]\label{thm:vergne}
Every naturally graded filiform Lie algebra is isomorphic to one of the following pairwise
non-isomorphic Lie algebras, given by their nonzero brackets in a basis $\{e_1,\dots,e_m\}$:
\begin{align*}
&\nn\ (m=n\ge3):&& [e_i,e_1]=e_{i+1},\quad 2\le i\le n-1;\\
&\QQ\ (m=2n\ge6):&& [e_i,e_1]=e_{i+1},\quad 2\le i\le 2n-2,\qquad [e_i,e_{2n+1-i}]=(-1)^ie_{2n},\quad 2\le i\le n.
\end{align*}
\end{theorem}

In $\QQ$ one has $[e_i,e_j]=(-1)^i\delta_{i+j,2n+1}\,e_{2n}$ for all $2\le i,j\le 2n-1$ (for $i>n$
this follows from antisymmetry, because $i$ and $2n+1-i$ have different parity), and
$[e_{2n-1},e_1]=0$. In both algebras the elements $e_1,e_2$ generate the algebra, and
$\dim N/[N,N]=2$.

Throughout the paper we assume $n\ge4$ when dealing with $\nn$ and $n\ge3$ when dealing with $\QQ$.
In the algebra $\nn$ we put $V=\spn\{e_2,\dots,e_n\}$, which is an abelian ideal of codimension one,
and we denote by $\sigma\colon V\to V$ the nilpotent operator $\sigma(e_i)=e_{i+1}$
($2\le i\le n-1$), $\sigma(e_n)=0$; thus $[v,e_1]=\sigma(v)$ for all $v\in V$. For convenience we put
$e_k=0$ for $k>n$ whenever we work in $V$.

The solvable Lie algebras with nilradical $\nn$ were classified by \v{S}nobl and Winternitz
\cite{SW05}; see also \cite{SWbook}. In the next theorem we list only the brackets that are not
brackets of the nilradical.

\begin{theorem}[\cite{SW05}]\label{thm:sw}
Let $n\ge4$. Every solvable complex Lie algebra with nilradical $\nn$ is isomorphic to one of the
following algebras.
\begin{itemize}
\item $\dim=n+1$, basis $\{e_1,\dots,e_n,x\}$:
\begin{align*}
\sone(\beta)\colon&\quad [e_1,x]=e_1,\quad [e_i,x]=(i-2+\beta)e_i,\ 2\le i\le n,\qquad \beta\in\C;\\
\stwo\colon&\quad [e_i,x]=e_i,\ 2\le i\le n;\\
\sthree\colon&\quad [e_1,x]=e_1+e_2,\quad [e_i,x]=(i-1)e_i,\ 2\le i\le n;\\
\sfour(\alpha)\colon&\quad [e_i,x]=e_i+\sum_{l=i+2}^{n}\alpha_{l+1-i}e_l,\ 2\le i\le n,\qquad \alpha=(\alpha_3,\dots,\alpha_{n-1})\ne0.
\end{align*}
\item $\dim=n+2$, basis $\{e_1,\dots,e_n,x_1,x_2\}$:
\[
\snt\colon\quad [e_1,x_1]=e_1,\quad [e_i,x_1]=(i-2)e_i,\ 3\le i\le n,\qquad [e_i,x_2]=e_i,\ 2\le i\le n.
\]
\end{itemize}
\end{theorem}

In $\sfour(\alpha)$ the first nonzero parameter $\alpha_k$ can be normalized to $1$; this
normalization plays no role below. It is convenient to allow $\alpha=0$ in the definition of
$\sfour(\alpha)$; then $\sfour(0)=\stwo$. We shall treat $\stwo$ and $\sfour(\alpha)$
simultaneously, and in this case we write $\Theta_\alpha\colon V\to V$ for the invertible operator
\[
\Theta_\alpha(v)=[v,x],\qquad \Theta_\alpha(e_i)=e_i+\sum_{l=i+2}^{n}\alpha_{l+1-i}e_l.
\]
Note that $\Theta_\alpha=\id_V+\sum_{k=3}^{n-1}\alpha_k\sigma^{k-1}$ is a polynomial in $\sigma$; in
particular $\Theta_\alpha$ commutes with $\sigma$.

Ancochea Berm\'udez, Campoamor-Stursberg and Garc\'{\i}a Vergnolle \cite{ACG} classified the
solvable Lie algebras with nilradical $\QQ$.

\begin{theorem}[\cite{ACG}]\label{thm:acg}
Let $n\ge3$. Every solvable complex Lie algebra with nilradical $\QQ$ is isomorphic to one of the
following algebras \textup{(}only the brackets not belonging to $\QQ$ are listed\textup{)}.
\begin{itemize}
\item $\dim=2n+1$, basis $\{e_1,\dots,e_{2n},x\}$:
\begin{align*}
\rr(\lambda)\colon&\quad [e_1,x]=e_1,\quad [e_i,x]=(i-2+\lambda)e_i,\ 2\le i\le 2n-1,\\
&\quad [e_{2n},x]=(2n-3+2\lambda)e_{2n};\\
\rr(2-n,\varepsilon)\colon&\quad [e_1,x]=e_1+\varepsilon e_{2n},\quad [e_i,x]=(i-n)e_i,\ 2\le i\le 2n-1,\\
&\quad [e_{2n},x]=e_{2n},\quad \varepsilon=\pm1;\\
\rr(\lambda_5,\dots,\lambda_{2n-1})\colon&\quad [e_{2+i},x]=e_{2+i}+\sum_{k=2}^{\lfloor(2n-2-i)/2\rfloor}\lambda_{2k+1}e_{2k+1+i},\ 0\le i\le 2n-6,\\
&\quad [e_{2n-i},x]=e_{2n-i},\ i=1,2,3,\qquad [e_{2n},x]=2e_{2n}.
\end{align*}
\item $\dim=2n+2$, basis $\{e_1,\dots,e_{2n},x_1,x_2\}$:
\begin{align*}
\rrr\colon&\quad [e_i,x_1]=ie_i,\ 1\le i\le 2n-1,\quad [e_{2n},x_1]=(2n+1)e_{2n},\\
&\quad [e_i,x_2]=e_i,\ 2\le i\le 2n-1,\quad [e_{2n},x_2]=2e_{2n}.
\end{align*}
\end{itemize}
\end{theorem}

In $\rr(\lambda_5,\dots,\lambda_{2n-1})$ the first nonzero parameter can be normalized to $1$; we
allow all values $(\lambda_5,\dots,\lambda_{2n-1})\in\C^{n-2}$, including $0$. We write $\lambda$
for this vector, $W=\spn\{e_2,\dots,e_{2n-1}\}$ and $\Theta_\lambda\colon W\to W$,
$\Theta_\lambda(w)=[w,x]$. Note that $\Theta_\lambda(W)\subseteq W$ and that $\Theta_\lambda$ is
invertible.

Over $\C$ the two algebras $\rr(2-n,1)$ and $\rr(2-n,-1)$ are isomorphic: the linear map fixing
$e_1$ and $x$, multiplying $e_i$ by $\sqrt{-1}$ for $2\le i\le 2n-1$ and sending $e_{2n}$ to
$-e_{2n}$ is an isomorphism $\rr(2-n,-1)\to\rr(2-n,1)$. We keep both values of $\varepsilon$, as in
\cite{ACG}, since all results below hold uniformly in $\varepsilon$.

\begin{remark}\label{rem:rho}
In all nine families the nilradical $N$ has codimension one or two, and we choose the
complementary elements $x$ (respectively $x_1,x_2$) as above; in the codimension two cases
$[x_1,x_2]=0$. We write $\rho$ (respectively $\rho_1,\rho_2$) for the restriction of $-\ad_x$
(respectively $-\ad_{x_a}$) to $N$, so that $\rho(y)=[y,x]$ for $y\in N$. These maps are
derivations of $N$, and they determine $R$ completely.
\end{remark}

The commutative post-Lie algebra structures on the algebras $\snt$ and $\rrr$ have been completely
studied in \cite{RA}.

\begin{theorem}[\cite{RA}]\label{thm:sn2}
Let $(\snt,\cdot,[-,-])$ be a nontrivial commutative post-Lie algebra structure on $\snt$. Then,
up to a change of basis, the nonzero products are
\[
x_1\cdot x_1=(n-2)^2e_n,\qquad x_1\cdot x_2=(n-2)e_n,\qquad x_2\cdot x_2=e_n.
\]
All other products of basis elements are zero.
\end{theorem}

\begin{theorem}[\cite{RA}]\label{thm:r22}
Let $(\rrr,\cdot,[-,-])$ be a nontrivial commutative post-Lie algebra structure on $\rrr$. Then,
up to a change of basis, the nonzero products are
\[
x_1\cdot x_1=(2n+1)^2e_{2n},\qquad x_1\cdot x_2=2(2n+1)e_{2n},\qquad x_2\cdot x_2=4e_{2n}.
\]
All other products of basis elements are zero.
\end{theorem}
\section{Derivations of the solvable Lie algebras}\label{sec:der}

In this section we compute the derivations of all solvable Lie algebras listed in
Theorems~\ref{thm:sw} and \ref{thm:acg}. Recall that a linear map $d\colon\g\to\g$ is a derivation of
a Lie algebra $\g$ if
\begin{equation}\label{eq:derid}
d([y,z])=[d(y),z]+[y,d(z)]\qquad\text{for all }y,z\in\g.
\end{equation}
Our method is the following. We first describe the derivations of the nilradicals $\nn$ and $\QQ$
by means of their generators $e_1,e_2$. For a solvable algebra $R=N\oplus Q$ we write the images of
the generators of $R$ as linear combinations of the basis vectors with unknown coefficients, apply
the identity \eqref{eq:derid} to suitable pairs of basis elements, and compare the coefficients of
the basis elements on both sides. When dealing with $\nn$ we use the convention $e_k=0$ for $k>n$.
The two algebras of codimension two, $\snt$ and $\rrr$, are treated by a different argument in
Proposition~\ref{prop:complete}.

\subsection{Derivations of the nilradicals}

\begin{lemma}\label{lem:der-nn}
Let $n\ge4$. Any derivation $d$ of the algebra $\nn$ has the form
\begin{equation}\label{eq:der-nn}
d(e_1)=\sum_{i=1}^{n}\alpha_ie_i,\qquad d(e_i)=\big((i-2)\alpha_1+\beta_2\big)e_i+\sum_{t=i+1}^{n}\beta_{t-i+2}e_t,\quad 2\le i\le n,
\end{equation}
where $\alpha_1,\dots,\alpha_n,\beta_2,\dots,\beta_n\in\C$. Conversely, every linear map of the
form \eqref{eq:der-nn} is a derivation. In particular, $\dim\Der(\nn)=2n-1$.
\end{lemma}

\begin{proof}
From the multiplication table of $\nn$ we see that $e_1$ and $e_2$ generate the algebra, since
$e_{i+1}=[e_i,e_1]$ for $2\le i\le n-1$. Hence a derivation is determined by the images of $e_1$
and $e_2$. We put
\[
d(e_1)=\sum_{i=1}^{n}\alpha_ie_i,\qquad d(e_2)=\sum_{i=1}^{n}\beta_ie_i.
\]
Consider the derivation identity for the elements $e_2$ and $e_1$. Since $[e_1,e_1]=0$,
$[e_2,e_1]=e_3$ and $[e_2,e_i]=0$ for $i\ge2$, we obtain
\begin{align*}
d(e_3)&=d([e_2,e_1])=[d(e_2),e_1]+[e_2,d(e_1)]
=\Big[\sum_{i=1}^{n}\beta_ie_i,e_1\Big]+\Big[e_2,\sum_{i=1}^{n}\alpha_ie_i\Big]
=\sum_{i=2}^{n-1}\beta_ie_{i+1}+\alpha_1e_3\\
&=(\alpha_1+\beta_2)e_3+\sum_{i=4}^{n}\beta_{i-1}e_i.
\end{align*}
Now we check the derivation identity for the elements $e_2$ and $e_3$. Since $[e_2,e_3]=0$,
$[e_1,e_3]=-e_4$, and $d(e_3)$ has no component along $e_1$, we get
\[
0=d([e_2,e_3])=[d(e_2),e_3]+[e_2,d(e_3)]=\beta_1[e_1,e_3]=-\beta_1e_4.
\]
Since $n\ge4$, this gives $\beta_1=0$, and thus $d(e_2)=\beta_2e_2+\sum_{t=3}^{n}\beta_te_t$.

We prove the equality
\[
d(e_i)=\big((i-2)\alpha_1+\beta_2\big)e_i+\sum_{t=i+1}^{n}\beta_{t-i+2}e_t
\]
for $2\le i\le n$ by induction on $i$. For $i=2$ and $i=3$ it was established above. Suppose that it
is true for some $i$ with $3\le i\le n-1$. Consider the derivation identity for the elements $e_i$
and $e_1$; since $[e_i,e_1]=e_{i+1}$, $[e_t,e_1]=e_{t+1}$ and $[e_i,e_t]=0$ for $t\ge2$, we have
\begin{align*}
d(e_{i+1})&=d([e_i,e_1])=[d(e_i),e_1]+[e_i,d(e_1)]\\
&=\Big[\big((i-2)\alpha_1+\beta_2\big)e_i+\sum_{t=i+1}^{n}\beta_{t-i+2}e_t,\ e_1\Big]+\Big[e_i,\sum_{t=1}^{n}\alpha_te_t\Big]\\
&=\big((i-2)\alpha_1+\beta_2\big)e_{i+1}+\sum_{t=i+1}^{n-1}\beta_{t-i+2}e_{t+1}+\alpha_1e_{i+1}
=\big((i-1)\alpha_1+\beta_2\big)e_{i+1}+\sum_{t=i+2}^{n}\beta_{t-i+1}e_t,
\end{align*}
which is the required formula for $i+1$. In particular $d(e_n)=((n-2)\alpha_1+\beta_2)e_n$.

It remains to check the derivation identity for the remaining pairs of basis elements. For
$2\le i,j\le n$ we have $[e_i,e_j]=0$, and $d(e_i),d(e_j)\in\spn\{e_2,\dots,e_n\}$, which is an
abelian subalgebra; hence both sides of \eqref{eq:derid} vanish. For the pair $(e_n,e_1)$ we have
$[e_n,e_1]=0$ and
$[d(e_n),e_1]+[e_n,d(e_1)]=((n-2)\alpha_1+\beta_2)[e_n,e_1]+\sum_t\alpha_t[e_n,e_t]=0$. Finally,
the computation of the induction step shows that \eqref{eq:derid} holds for the pairs $(e_i,e_1)$,
$2\le i\le n-1$, for every map of the form \eqref{eq:der-nn}. Thus the maps \eqref{eq:der-nn} are
exactly the derivations of $\nn$, and they depend on the $2n-1$ free parameters
$\alpha_1,\dots,\alpha_n,\beta_2,\dots,\beta_n$.
\end{proof}

In the algebra $\QQ$ we have $[e_i,e_j]=(-1)^i\delta_{i+j,2n+1}e_{2n}$ for $2\le i,j\le 2n-1$ (see
Section~\ref{sec:prelim}), $[e_i,e_1]=e_{i+1}$ for $2\le i\le 2n-2$, $[e_{2n-1},e_1]=0$, and $e_{2n}$
is central. We shall use these relations without further mention.

\begin{lemma}\label{lem:der-Q}
Let $n\ge3$. Any derivation $d$ of the algebra $\QQ$ has the form
\begin{equation}\label{eq:der-Q}
\begin{aligned}
d(e_1)&=\alpha_1e_1+\sum_{i=3}^{2n}\alpha_ie_i,\qquad d(e_2)=\beta_2e_2+\sum_{k=1}^{n-1}\beta_{2k+1}e_{2k+1}+\beta_{2n}e_{2n},\\
d(e_i)&=\big((i-2)\alpha_1+\beta_2\big)e_i+\sum_{k=1}^{\lfloor(2n-i)/2\rfloor}\beta_{2k+1}e_{i+2k-1}+(-1)^{i-1}\alpha_{2n+2-i}e_{2n},\quad 3\le i\le 2n-1,\\
d(e_{2n})&=\big((2n-3)\alpha_1+2\beta_2\big)e_{2n},
\end{aligned}
\end{equation}
where $\alpha_1,\alpha_3,\dots,\alpha_{2n},\beta_2,\beta_3,\beta_5,\dots,\beta_{2n-1},\beta_{2n}\in\C$.
Conversely, every linear map of the form \eqref{eq:der-Q} is a derivation. In particular,
$\dim\Der(\QQ)=3n$.
\end{lemma}

\begin{proof}
The elements $e_1,e_2$ generate $\QQ$, because $e_{i+1}=[e_i,e_1]$ for $2\le i\le 2n-2$ and
$e_{2n}=[e_2,e_{2n-1}]$. We put
\[
d(e_1)=\sum_{i=1}^{2n}\alpha_ie_i,\qquad d(e_2)=\sum_{i=1}^{2n}\beta_ie_i.
\]
Consider the derivation identity for the elements $e_2,e_1$. Since $[e_2,e_i]=\delta_{i,2n-1}e_{2n}$
for $i\ge2$ and $[e_{2n-1},e_1]=[e_{2n},e_1]=0$,
\begin{align*}
d(e_3)&=d([e_2,e_1])=[d(e_2),e_1]+[e_2,d(e_1)]=\sum_{i=2}^{2n-2}\beta_ie_{i+1}+\alpha_1e_3+\alpha_{2n-1}e_{2n}\\
&=(\alpha_1+\beta_2)e_3+\sum_{t=4}^{2n-1}\beta_{t-1}e_t+\alpha_{2n-1}e_{2n}.
\end{align*}
Next we use the pair $e_2,e_3$. We have $[e_2,e_3]=0$ (as $2+3<2n+1$), $[e_1,e_3]=-e_4$,
$[e_{2n-2},e_3]=-[e_3,e_{2n-2}]=e_{2n}$ and $[e_2,e_{2n-1}]=e_{2n}$. Since the coefficient of
$e_{2n-1}$ in $d(e_3)$ is $\beta_{2n-2}$, we obtain
\[
0=d([e_2,e_3])=[d(e_2),e_3]+[e_2,d(e_3)]=-\beta_1e_4+\beta_{2n-2}e_{2n}+\beta_{2n-2}e_{2n}.
\]
Hence $\beta_1=0$ and $\beta_{2n-2}=0$.

Now we prove by induction that for $3\le i\le 2n-1$
\begin{equation}\label{eq:der-Q-ind}
d(e_i)=\big((i-2)\alpha_1+\beta_2\big)e_i+\sum_{t=i+1}^{2n-1}\beta_{t-i+2}e_t+(-1)^{i-1}\alpha_{2n+2-i}e_{2n}.
\end{equation}
For $i=3$ this is the formula above. Assume \eqref{eq:der-Q-ind} for some $i$ with $3\le i\le 2n-2$.
Using $[e_i,e_t]=(-1)^i\delta_{t,2n+1-i}e_{2n}$ for $t\ge2$ (note that $2n+1-i\ge3$, so the term
$\alpha_2[e_i,e_2]$ does not contribute), we get
\begin{align*}
d(e_{i+1})&=d([e_i,e_1])=[d(e_i),e_1]+[e_i,d(e_1)]\\
&=\Big[\big((i-2)\alpha_1+\beta_2\big)e_i+\sum_{t=i+1}^{2n-1}\beta_{t-i+2}e_t+(-1)^{i-1}\alpha_{2n+2-i}e_{2n},\ e_1\Big]+\Big[e_i,\sum_{t=1}^{2n}\alpha_te_t\Big]\\
&=\big((i-2)\alpha_1+\beta_2\big)e_{i+1}+\sum_{t=i+1}^{2n-2}\beta_{t-i+2}e_{t+1}+\alpha_1e_{i+1}+(-1)^i\alpha_{2n+1-i}e_{2n}\\
&=\big((i-1)\alpha_1+\beta_2\big)e_{i+1}+\sum_{t=i+2}^{2n-1}\beta_{t-i+1}e_t+(-1)^i\alpha_{2n+1-i}e_{2n},
\end{align*}
which is \eqref{eq:der-Q-ind} for $i+1$. In particular
$d(e_{2n-1})=((2n-3)\alpha_1+\beta_2)e_{2n-1}+\alpha_3e_{2n}$.

The derivation identity for the pair $e_{2n-1},e_1$ gives, since $[e_{2n-1},e_1]=0$ and
$[e_{2n-1},e_2]=-e_{2n}$,
\[
0=[d(e_{2n-1}),e_1]+[e_{2n-1},d(e_1)]=\alpha_2[e_{2n-1},e_2]=-\alpha_2e_{2n},
\]
so $\alpha_2=0$. For the pair $e_2,e_{2n-1}$ we obtain
\begin{align*}
d(e_{2n})&=d([e_2,e_{2n-1}])=[d(e_2),e_{2n-1}]+[e_2,d(e_{2n-1})]=\beta_2e_{2n}+\big((2n-3)\alpha_1+\beta_2\big)e_{2n}\\
&=\big((2n-3)\alpha_1+2\beta_2\big)e_{2n}.
\end{align*}

Now consider the derivation identity for the pairs $e_i,e_j$ with $2\le i<j\le 2n-1$. Denote by
$c_i(t)$ the coefficient of $e_t$ in $d(e_i)$ ($2\le t\le 2n-1$); by \eqref{eq:der-Q-ind} (and the
formula for $d(e_2)$) we have $c_i(t)=0$ for $t<i$, $c_i(i)=(i-2)\alpha_1+\beta_2$ and
$c_i(t)=\beta_{t-i+2}$ for $t>i$. Since $[e_t,e_j]=(-1)^t\delta_{t+j,2n+1}e_{2n}$, we have
\[
[d(e_i),e_j]+[e_i,d(e_j)]=\Big((-1)^{j+1}c_i(2n+1-j)+(-1)^ic_j(2n+1-i)\Big)e_{2n}.
\]
If $i+j>2n+1$, then $2n+1-j<i$ and $2n+1-i<j$, so both sides of \eqref{eq:derid} vanish. If
$i+j=2n+1$, the right hand side equals
$(-1)^i\big((i-2)\alpha_1+\beta_2+(j-2)\alpha_1+\beta_2\big)e_{2n}=(-1)^i((2n-3)\alpha_1+2\beta_2)e_{2n}=d((-1)^ie_{2n})=d([e_i,e_j])$.
If $s:=i+j<2n+1$, then $d([e_i,e_j])=0$ and the right hand side equals
\[
\big((-1)^{j+1}+(-1)^i\big)\beta_{2n+3-s}\,e_{2n}.
\]
If $s$ is even, $i$ and $j$ have the same parity and the bracket vanishes. If $s$ is odd, then
$(-1)^{j+1}=(-1)^i$ and we obtain $\beta_{2n+3-s}=0$. Since $s$ runs over all odd numbers with
$5\le s\le 2n-1$, we get $\beta_m=0$ for all even $m$ with $4\le m\le 2n-2$. Consequently
\eqref{eq:der-Q-ind} takes the form stated in \eqref{eq:der-Q}: the sum
$\sum_{t>i}\beta_{t-i+2}e_t$ reduces to the terms with $t-i+2=2k+1$ odd, i.e.\
$t=i+2k-1\le 2n-1$.

Finally, the pairs involving $e_{2n}$ give nothing new because $d(e_{2n})\in\C e_{2n}$ and $e_{2n}$
is central, the pairs $(e_i,e_1)$, $2\le i\le 2n-2$, are satisfied by the construction above, and
the pairs $(e_{2n-1},e_1)$, $(e_i,e_j)$ have been treated. Hence the maps \eqref{eq:der-Q} are
exactly the derivations of $\QQ$. They depend on the $2n-1$ parameters
$\alpha_1,\alpha_3,\dots,\alpha_{2n}$ and the $n+1$ parameters
$\beta_2,\beta_3,\beta_5,\dots,\beta_{2n-1},\beta_{2n}$, so $\dim\Der(\QQ)=3n$.
\end{proof}
\subsection{Derivations of the solvable Lie algebras with nilradical \texorpdfstring{$\nn$}{n(n,1)}}
Let $R$ be one of the algebras of dimension $n+1$ of Theorem~\ref{thm:sw}. By
Proposition~\ref{prop:nilrad} the nilradical $N=\nn$ is invariant under every derivation $d$ of $R$,
so $d|_N$ is a derivation of $\nn$ and Lemma~\ref{lem:der-nn} applies to it. We write
\begin{gather*}
d(e_1)=\sum_{i=1}^{n}\alpha_ie_i,\qquad d(e_i)=\big((i-2)\alpha_1+\beta_2\big)e_i+\sum_{t=i+1}^{n}\beta_{t-i+2}e_t\quad(2\le i\le n),\\
d(x)=\sum_{i=1}^{n}\delta_ie_i+\delta_{n+1}x,
\end{gather*}
and we determine the remaining restrictions from the derivation identity applied to the pairs
$(e_i,x)$.

\begin{theorem}\label{thm:der-s1}
Let $n\ge4$ and $\beta\in\C$. Any derivation $d$ of the algebra $\sone(\beta)$ has the form
\begin{align*}
d(e_1)&=\sum_{i=1}^{n}\alpha_ie_i,\qquad d(e_i)=\big((i-2)\alpha_1+\beta_2\big)e_i+\beta_3e_{i+1},\quad 2\le i\le n,\\
d(x)&=-\beta_3e_1+\sum_{i=2}^{n-1}(i-2+\beta)\alpha_{i+1}e_i+\delta_ne_n,
\end{align*}
with the restriction $(\beta-1)\alpha_2=0$. In particular $\dim\Der(\sone(\beta))=n+3$ if $\beta=1$, and
$\dim\Der(\sone(\beta))=n+2$ otherwise.
\end{theorem}

\begin{proof}
Consider the condition of derivation for the elements $e_1$ and $x$. Since $[e_1,x]=e_1$,
$[e_i,x]=(i-2+\beta)e_i$ and $[e_1,e_i]=-e_{i+1}$ for $2\le i\le n$, we get
\begin{align*}
d([e_1,x])&=[d(e_1),x]+[e_1,d(x)]=\Big[\sum_{i=1}^{n}\alpha_ie_i,x\Big]+\Big[e_1,\sum_{i=1}^{n}\delta_ie_i+\delta_{n+1}x\Big]\\
&=\alpha_1e_1+\sum_{i=2}^{n}(i-2+\beta)\alpha_ie_i-\sum_{i=3}^{n}\delta_{i-1}e_i+\delta_{n+1}e_1\\
&=(\alpha_1+\delta_{n+1})e_1+\beta\alpha_2e_2+\sum_{i=3}^{n}\big((i-2+\beta)\alpha_i-\delta_{i-1}\big)e_i.
\end{align*}
On the other hand, $d([e_1,x])=d(e_1)=\sum_{i=1}^{n}\alpha_ie_i$. Comparing the coefficients of the
basis elements we obtain
\[
\delta_{n+1}=0,\qquad(\beta-1)\alpha_2=0,\qquad\delta_i=(i-2+\beta)\alpha_{i+1},\quad 2\le i\le n-1.
\]
Now consider the condition of derivation for the elements $e_2$ and $x$. Since $[e_2,x]=\beta e_2$,
\begin{align*}
\beta\sum_{i=2}^{n}\beta_ie_i&=\beta d(e_2)=d([e_2,x])=[d(e_2),x]+[e_2,d(x)]=\Big[\sum_{i=2}^{n}\beta_ie_i,x\Big]+\Big[e_2,\sum_{i=1}^{n}\delta_ie_i\Big]\\
&=\sum_{i=2}^{n}(i-2+\beta)\beta_ie_i+\delta_1e_3=\beta\beta_2e_2+\big((1+\beta)\beta_3+\delta_1\big)e_3+\sum_{i=4}^{n}(i-2+\beta)\beta_ie_i.
\end{align*}
Comparing the coefficients of the basis elements we obtain
\[
\delta_1=-\beta_3,\qquad(i-2)\beta_i=0,\ \text{i.e.}\ \beta_i=0,\quad 4\le i\le n.
\]
Therefore $d(e_i)=((i-2)\alpha_1+\beta_2)e_i+\beta_3e_{i+1}$ for $2\le i\le n$, and $d(x)$ has the
stated form.

It remains to check the pairs $(e_i,x)$ with $3\le i\le n$. Since $[e_i,x]=(i-2+\beta)e_i$,
$[e_i,e_1]=e_{i+1}$ and $[e_i,e_j]=0$ for $j\ge2$,
\begin{align*}
[d(e_i),x]+[e_i,d(x)]&=\big((i-2)\alpha_1+\beta_2\big)(i-2+\beta)e_i+(i-1+\beta)\beta_3e_{i+1}+\delta_1e_{i+1}\\
&=(i-2+\beta)\Big(\big((i-2)\alpha_1+\beta_2\big)e_i+\beta_3e_{i+1}\Big)=(i-2+\beta)d(e_i)=d([e_i,x]),
\end{align*}
because $\delta_1=-\beta_3$. Thus no new restrictions appear. The free parameters are
$\alpha_1,\dots,\alpha_n$ (with $\alpha_2=0$ if $\beta\ne1$), $\beta_2,\beta_3$ and $\delta_n$, which
gives the dimension.
\end{proof}

\begin{theorem}\label{thm:der-s2}
Let $n\ge4$. Any derivation $d$ of the algebra $\stwo$ has the form
\begin{align*}
d(e_1)&=\alpha_1e_1+\sum_{i=3}^{n}\alpha_ie_i,\qquad d(e_i)=\big((i-2)\alpha_1+\beta_2\big)e_i+\sum_{t=i+1}^{n}\beta_{t-i+2}e_t,\quad 2\le i\le n,\\
d(x)&=\sum_{i=2}^{n-1}\alpha_{i+1}e_i+\delta_ne_n.
\end{align*}
In particular $\dim\Der(\stwo)=2n-1$.
\end{theorem}

\begin{proof}
Consider the condition of derivation for the elements $e_1$ and $x$. Since $[e_1,x]=0$,
$[e_i,x]=e_i$ and $[e_1,e_i]=-e_{i+1}$ for $2\le i\le n$,
\[
0=d([e_1,x])=[d(e_1),x]+[e_1,d(x)]=\sum_{i=2}^{n}\alpha_ie_i-\sum_{i=2}^{n-1}\delta_ie_{i+1}=\alpha_2e_2+\sum_{i=3}^{n}(\alpha_i-\delta_{i-1})e_i.
\]
Hence $\alpha_2=0$ and $\delta_i=\alpha_{i+1}$ for $2\le i\le n-1$. Now consider the elements $e_2$
and $x$. Since $[e_2,x]=e_2$,
\[
\sum_{t=2}^{n}\beta_te_t=d(e_2)=d([e_2,x])=[d(e_2),x]+[e_2,d(x)]=\sum_{t=2}^{n}\beta_te_t+\delta_1e_3+\delta_{n+1}e_2,
\]
so $\delta_1=\delta_{n+1}=0$. Finally, for $3\le i\le n$,
\[
[d(e_i),x]+[e_i,d(x)]=d(e_i)+\delta_1e_{i+1}+\delta_{n+1}e_i=d(e_i)=d([e_i,x]),
\]
so no new restrictions appear. The free parameters are $\alpha_1,\alpha_3,\dots,\alpha_n$,
$\beta_2,\dots,\beta_n$ and $\delta_n$.
\end{proof}

\begin{theorem}\label{thm:der-s3}
Let $n\ge4$. Any derivation $d$ of the algebra $\sthree$ has the form
\begin{align*}
d(e_1)&=\sum_{i=1}^{n}\alpha_ie_i,\qquad d(e_i)=(i-1)\alpha_1e_i+\beta_3e_{i+1},\quad 2\le i\le n,\\
d(x)&=-\beta_3e_1+(\alpha_3-\beta_3)e_2+\sum_{i=3}^{n-1}(i-1)\alpha_{i+1}e_i+\delta_ne_n.
\end{align*}
In particular $\dim\Der(\sthree)=n+2$.
\end{theorem}

\begin{proof}
Consider the condition of derivation for the elements $e_2$ and $x$. Since $[e_2,x]=e_2$,
$[e_i,x]=(i-1)e_i$ for $i\ge2$, and $[e_2,e_1]=e_3$,
\begin{align*}
\sum_{i=2}^{n}\beta_ie_i&=d(e_2)=d([e_2,x])=[d(e_2),x]+[e_2,d(x)]=\Big[\sum_{i=2}^{n}\beta_ie_i,x\Big]+\Big[e_2,\sum_{i=1}^{n}\delta_ie_i+\delta_{n+1}x\Big]\\
&=\sum_{i=2}^{n}(i-1)\beta_ie_i+\delta_1e_3+\delta_{n+1}e_2.
\end{align*}
Comparing the coefficients of the basis elements we obtain
\[
\delta_{n+1}=0,\qquad\delta_1=-\beta_3,\qquad\beta_i=0,\quad 4\le i\le n.
\]
Now consider the condition of derivation for the elements $e_1$ and $x$. Since $[e_1,x]=e_1+e_2$,
\begin{align*}
d([e_1,x])&=[d(e_1),x]+[e_1,d(x)]=\Big[\sum_{i=1}^{n}\alpha_ie_i,x\Big]+\Big[e_1,\sum_{i=1}^{n}\delta_ie_i\Big]\\
&=\alpha_1(e_1+e_2)+\sum_{i=2}^{n}(i-1)\alpha_ie_i-\sum_{i=2}^{n-1}\delta_ie_{i+1}.
\end{align*}
On the other hand,
\[
d([e_1,x])=d(e_1)+d(e_2)=\sum_{i=1}^{n}\alpha_ie_i+\beta_2e_2+\beta_3e_3.
\]
Comparing the coefficients of $e_2$, $e_3$ and $e_i$ ($4\le i\le n$) we obtain
\[
\beta_2=\alpha_1,\qquad\delta_2=\alpha_3-\beta_3,\qquad\delta_i=(i-1)\alpha_{i+1},\quad 3\le i\le n-1.
\]
Hence $d(e_i)=((i-2)\alpha_1+\beta_2)e_i+\beta_3e_{i+1}=(i-1)\alpha_1e_i+\beta_3e_{i+1}$ for
$2\le i\le n$. For the pairs $(e_i,x)$ with $3\le i\le n$ we have
\[
[d(e_i),x]+[e_i,d(x)]=(i-1)^2\alpha_1e_i+i\beta_3e_{i+1}+\delta_1e_{i+1}=(i-1)\big((i-1)\alpha_1e_i+\beta_3e_{i+1}\big)=d([e_i,x]),
\]
so there are no further restrictions. The free parameters are $\alpha_1,\dots,\alpha_n$, $\beta_3$
and $\delta_n$.
\end{proof}

For the algebra $\sfour(\alpha)$ we denote the parameters of the algebra by
$\alpha_3,\dots,\alpha_{n-1}$ and the coefficients of a derivation by $a_i,b_i,c_i$. We recall that
$[e_1,x]=0$ and
\[
[e_i,x]=e_i+\sum_{l=i+2}^{n}\alpha_{l+1-i}e_l,\qquad 2\le i\le n.
\]

\begin{theorem}\label{thm:der-s4}
Let $n\ge4$ and $(\alpha_3,\dots,\alpha_{n-1})\ne(0,\dots,0)$. Any derivation $d$ of the algebra
$\sfour(\alpha)$ has the form
\begin{align*}
d(e_1)&=\sum_{i=3}^{n}a_ie_i,\qquad d(e_i)=b_2e_i+\sum_{t=i+1}^{n}b_{t-i+2}e_t,\quad 2\le i\le n,\\
d(x)&=a_3e_2+\sum_{i=3}^{n-1}\Big(a_{i+1}+\sum_{t=3}^{i-1}\alpha_ta_{i-t+2}\Big)e_i+c_ne_n.
\end{align*}
In particular $\dim\Der(\sfour(\alpha))=2n-2$.
\end{theorem}

\begin{proof}
By Lemma~\ref{lem:der-nn} we can write
\begin{gather*}
d(e_1)=\sum_{i=1}^{n}a_ie_i,\qquad d(e_i)=\big((i-2)a_1+b_2\big)e_i+\sum_{t=i+1}^{n}b_{t-i+2}e_t,\quad 2\le i\le n,\\
d(x)=\sum_{i=1}^{n}c_ie_i+c_{n+1}x.
\end{gather*}
Consider the condition of derivation for the elements $e_1$ and $x$. Since $[e_1,x]=0$ and
$[e_1,e_i]=-e_{i+1}$,
\[
0=d([e_1,x])=[d(e_1),x]+[e_1,d(x)]=\sum_{i=2}^{n}a_i\Big(e_i+\sum_{l=i+2}^{n}\alpha_{l+1-i}e_l\Big)-\sum_{i=2}^{n-1}c_ie_{i+1}.
\]
The coefficient of $e_2$ is $a_2$, the coefficient of $e_3$ is $a_3-c_2$, and for $4\le j\le n$ the
coefficient of $e_j$ is $a_j+\sum_{i=2}^{j-2}\alpha_{j+1-i}a_i-c_{j-1}$. Hence $a_2=0$, $c_2=a_3$
and, putting $t=j+1-i$,
\[
c_i=a_{i+1}+\sum_{t=3}^{i-1}\alpha_ta_{i-t+2},\qquad 3\le i\le n-1.
\]
Now consider the condition of derivation for the elements $e_2$ and $x$. Since
$[e_2,x]=e_2+\sum_{l=4}^{n}\alpha_{l-1}e_l$, we have on the one hand
\begin{align*}
d([e_2,x])&=d(e_2)+\sum_{l=4}^{n}\alpha_{l-1}d(e_l)\\
&=b_2e_2+\sum_{t=3}^{n}b_te_t+\sum_{l=4}^{n}\alpha_{l-1}\Big(\big((l-2)a_1+b_2\big)e_l+\sum_{t=l+1}^{n}b_{t-l+2}e_t\Big),
\end{align*}
and on the other hand, since $[e_2,e_1]=e_3$ and $[e_2,e_t]=0$ for $t\ge2$,
\begin{align*}
[d(e_2),x]+[e_2,d(x)]&=\sum_{t=2}^{n}b_t\Big(e_t+\sum_{l=t+2}^{n}\alpha_{l+1-t}e_l\Big)+c_1e_3+c_{n+1}\Big(e_2+\sum_{l=4}^{n}\alpha_{l-1}e_l\Big).
\end{align*}
For $m\ge4$ the terms $\sum_l\alpha_{l-1}b_2e_l+\sum_l\sum_{t>l}\alpha_{l-1}b_{t-l+2}e_t$ in the first
expression contribute $\sum_{l=4}^{m}\alpha_{l-1}b_{m-l+2}$ to the coefficient of $e_m$, while the
double sum $\sum_t\sum_{l\ge t+2}b_t\alpha_{l+1-t}e_l$ in the second expression contributes
$\sum_{t=2}^{m-2}b_t\alpha_{m+1-t}$; the substitution $t=m-l+2$ shows that these contributions
coincide. Therefore, comparing the coefficients of $e_2$, $e_3$ and $e_l$ ($4\le l\le n$) we obtain
\[
c_{n+1}=0,\qquad c_1=0,\qquad(l-2)\alpha_{l-1}a_1=0,\quad 4\le l\le n.
\]
Since $(\alpha_3,\dots,\alpha_{n-1})\ne(0,\dots,0)$, we conclude that $a_1=0$.

With $a_1=c_1=c_{n+1}=0$, the restriction of $d$ to $V=\spn\{e_2,\dots,e_n\}$ is
$b_2\id+\sum_{p\ge1}b_{p+2}\sigma^p$ and the map $v\mapsto[v,x]$ on $V$ is
$\Theta_\alpha=\id+\sum_k\alpha_k\sigma^{k-1}$; both are polynomials in the shift
$\sigma(e_i)=e_{i+1}$ and therefore commute. Consequently, for $2\le i\le n$,
\[
d([e_i,x])=d(\Theta_\alpha(e_i))=\Theta_\alpha(d(e_i))=[d(e_i),x]=[d(e_i),x]+[e_i,d(x)],
\]
because $d(x)\in V$ and $V$ is abelian. Thus the pairs $(e_i,x)$ give no further restrictions, and
$d$ has the stated form. The free parameters are $a_3,\dots,a_n$, $b_2,\dots,b_n$ and $c_n$, that is,
$2n-2$ parameters.
\end{proof}
\subsection{Derivations of the solvable Lie algebras with nilradical \texorpdfstring{$\QQ$}{Q(2n)}}
For the algebras of dimension $2n+1$ with nilradical $\QQ$ we use the generators $e_1,e_2,x$, as in
the proof of Lemma~\ref{lem:der-Q}.

\begin{theorem}\label{thm:der-r1}
Let $n\ge3$ and $\lambda\in\C$. Any derivation $d$ of the algebra $\rr(\lambda)$ has the form
\begin{align*}
d(e_1)&=\alpha_1e_1+\sum_{i=3}^{2n}\alpha_ie_i,\qquad d(e_2)=\beta_2e_2+\beta_3e_3+\beta_{2n}e_{2n},\\
d(e_i)&=\big((i-2)\alpha_1+\beta_2\big)e_i+\beta_3e_{i+1}+(-1)^{i-1}\alpha_{2n+2-i}e_{2n},\quad 3\le i\le 2n-2,\\
d(e_{2n-1})&=\big((2n-3)\alpha_1+\beta_2\big)e_{2n-1}+\alpha_3e_{2n},\qquad d(e_{2n})=\big((2n-3)\alpha_1+2\beta_2\big)e_{2n},\\
d(x)&=-\beta_3e_1+\sum_{i=2}^{2n-2}(i-2+\lambda)\alpha_{i+1}e_i+(3-2n-\lambda)\beta_{2n}e_{2n-1}+\delta_{2n}e_{2n},
\end{align*}
with the restriction $(n-2+\lambda)\alpha_{2n}=0$. In particular $\dim\Der(\rr(\lambda))=2n+3$ if
$\lambda=2-n$ and $\dim\Der(\rr(\lambda))=2n+2$ otherwise.
\end{theorem}

\begin{proof}
The algebra $\rr(\lambda)$ is generated by $e_1,e_2$ and $x$. We put
\[
d(e_1)=\sum_{i=1}^{2n}\alpha_ie_i+\alpha_{2n+1}x,\qquad d(e_2)=\sum_{i=1}^{2n}\beta_ie_i+\beta_{2n+1}x,\qquad d(x)=\sum_{i=1}^{2n}\delta_ie_i+\delta_{2n+1}x.
\]
Consider the condition of derivation for the elements $e_1$ and $x$. Since $[e_1,x]=e_1$,
$[e_i,x]=(i-2+\lambda)e_i$ ($2\le i\le 2n-1$), $[e_{2n},x]=(2n-3+2\lambda)e_{2n}$, and
$[e_1,e_i]=-e_{i+1}$ ($2\le i\le 2n-2$),
\begin{align*}
d([e_1,x])&=[d(e_1),x]+[e_1,d(x)]=\Big[\sum_{i=1}^{2n}\alpha_ie_i+\alpha_{2n+1}x,\ x\Big]+\Big[e_1,\sum_{i=1}^{2n}\delta_ie_i+\delta_{2n+1}x\Big]\\
&=\alpha_1e_1+\sum_{i=2}^{2n-1}(i-2+\lambda)\alpha_ie_i+(2n-3+2\lambda)\alpha_{2n}e_{2n}-\sum_{i=3}^{2n-1}\delta_{i-1}e_i+\delta_{2n+1}e_1.
\end{align*}
On the other hand $d([e_1,x])=d(e_1)=\sum_{i=1}^{2n}\alpha_ie_i+\alpha_{2n+1}x$. Comparing the
coefficients of the basis elements we obtain
\[
\alpha_{2n+1}=0,\quad\delta_{2n+1}=0,\quad(\lambda-1)\alpha_2=0,\quad(n-2+\lambda)\alpha_{2n}=0,\quad\delta_i=(i-2+\lambda)\alpha_{i+1},\ 2\le i\le 2n-2.
\]
Now consider the condition of derivation for the elements $e_2$ and $x$. Since $[e_2,x]=\lambda e_2$,
$[e_2,e_1]=e_3$ and $[e_2,e_{2n-1}]=e_{2n}$,
\[
d([e_2,x])=[d(e_2),x]+[e_2,d(x)]=\beta_1e_1+\sum_{i=2}^{2n-1}(i-2+\lambda)\beta_ie_i+(2n-3+2\lambda)\beta_{2n}e_{2n}+\delta_1e_3+\delta_{2n-1}e_{2n}.
\]
On the other hand $d([e_2,x])=\lambda d(e_2)=\lambda\sum_{i=1}^{2n}\beta_ie_i+\lambda\beta_{2n+1}x$.
Comparing the coefficients of the basis elements we obtain
\begin{equation}\label{eq:r1-e2x}
(\lambda-1)\beta_1=0,\quad\lambda\beta_{2n+1}=0,\quad\delta_1=-\beta_3,\quad\beta_i=0\ (4\le i\le 2n-1),\quad\delta_{2n-1}=(3-2n-\lambda)\beta_{2n}.
\end{equation}
From the derivation property for the pair $e_2,e_1$ we have, using $[x,e_1]=-e_1$,
\begin{align*}
d(e_3)&=[d(e_2),e_1]+[e_2,d(e_1)]=\big[\beta_1e_1+\beta_2e_2+\beta_3e_3+\beta_{2n}e_{2n}+\beta_{2n+1}x,\ e_1\big]+\Big[e_2,\sum_{i=1}^{2n}\alpha_ie_i\Big]\\
&=-\beta_{2n+1}e_1+(\alpha_1+\beta_2)e_3+\beta_3e_4+\alpha_{2n-1}e_{2n}.
\end{align*}
Now we use the pair $e_2,e_3$. Since $[e_2,e_3]=0$, $[e_1,e_3]=-e_4$, $[x,e_3]=-(1+\lambda)e_3$ and
$[e_2,e_1]=e_3$, while $[e_2,e_3]=[e_2,e_4]=[e_2,e_{2n}]=0$,
\[
0=[d(e_2),e_3]+[e_2,d(e_3)]=-\beta_1e_4-(1+\lambda)\beta_{2n+1}e_3-\beta_{2n+1}e_3=-\beta_1e_4-(2+\lambda)\beta_{2n+1}e_3.
\]
Hence $\beta_1=0$ and $(2+\lambda)\beta_{2n+1}=0$; together with $\lambda\beta_{2n+1}=0$ this gives
$\beta_{2n+1}=0$.

Thus $d(e_1),d(e_2)\in\QQ$. Since $e_1,e_2$ generate $\QQ$, we get $d(\QQ)\subseteq\QQ$, and
$d|_{\QQ}$ is a derivation of $\QQ$. By Lemma~\ref{lem:der-Q} we have $\alpha_2=0$, and, taking into
account $\beta_i=0$ for $4\le i\le 2n-1$, we obtain $d(e_2)=\beta_2e_2+\beta_3e_3+\beta_{2n}e_{2n}$
and the stated formulas for $d(e_i)$, $3\le i\le 2n$.

It remains to check the pairs $(e_i,x)$ for $3\le i\le 2n$. For $3\le i\le 2n-2$, using
$[e_i,e_1]=e_{i+1}$ and $[e_i,e_{2n+1-i}]=(-1)^ie_{2n}$,
\begin{align*}
[d(e_i),x]+[e_i,d(x)]&=(i-2+\lambda)\big((i-2)\alpha_1+\beta_2\big)e_i+(i-1+\lambda)\beta_3e_{i+1}\\
&\quad+(-1)^{i-1}(2n-3+2\lambda)\alpha_{2n+2-i}e_{2n}+\delta_1e_{i+1}+(-1)^i\delta_{2n+1-i}e_{2n}.
\end{align*}
Comparing with $d([e_i,x])=(i-2+\lambda)d(e_i)$, the coefficient of $e_{i+1}$ gives again
$\delta_1=-\beta_3$, and the coefficient of $e_{2n}$ gives
$\delta_{2n+1-i}=(2n-1-i+\lambda)\alpha_{2n+2-i}$, which coincides with the relation
$\delta_j=(j-2+\lambda)\alpha_{j+1}$ for $j=2n+1-i$. For $i=2n-1$, using $[e_{2n-1},e_2]=-e_{2n}$,
\[
[d(e_{2n-1}),x]+[e_{2n-1},d(x)]=(2n-3+\lambda)\big((2n-3)\alpha_1+\beta_2\big)e_{2n-1}+(2n-3+2\lambda)\alpha_3e_{2n}-\delta_2e_{2n},
\]
and comparing with $(2n-3+\lambda)d(e_{2n-1})$ we obtain $\delta_2=\lambda\alpha_3$, which is already
known. For $i=2n$ both sides are equal to $(2n-3+2\lambda)((2n-3)\alpha_1+2\beta_2)e_{2n}$. Hence no
new restrictions appear. The free parameters are $\alpha_1,\alpha_3,\dots,\alpha_{2n-1}$,
$\alpha_{2n}$ (only if $\lambda=2-n$), $\beta_2,\beta_3,\beta_{2n}$ and $\delta_{2n}$.
\end{proof}

\begin{theorem}\label{thm:der-r2}
Let $n\ge3$ and $\varepsilon=\pm1$. Any derivation $d$ of the algebra $\rr(2-n,\varepsilon)$ has the
form
\begin{align*}
d(e_1)&=\alpha_1e_1+\sum_{i=3}^{2n}\alpha_ie_i,\qquad d(e_2)=(2-n)\alpha_1e_2+\beta_3e_3+\beta_{2n}e_{2n},\\
d(e_i)&=(i-n)\alpha_1e_i+\beta_3e_{i+1}+(-1)^{i-1}\alpha_{2n+2-i}e_{2n},\quad 3\le i\le 2n-2,\\
d(e_{2n-1})&=(n-1)\alpha_1e_{2n-1}+\alpha_3e_{2n},\qquad d(e_{2n})=\alpha_1e_{2n},\\
d(x)&=-\beta_3e_1+\sum_{i=2}^{2n-2}(i-n)\alpha_{i+1}e_i+(1-n)\beta_{2n}e_{2n-1}+\delta_{2n}e_{2n}.
\end{align*}
In particular $\dim\Der(\rr(2-n,\varepsilon))=2n+2$.
\end{theorem}

\begin{proof}
The algebra $\rr(2-n,\varepsilon)$ is generated by $e_1,e_2$ and $x$. We put
\[
d(e_1)=\sum_{i=1}^{2n}\alpha_ie_i+\alpha_{2n+1}x,\qquad d(e_2)=\sum_{i=1}^{2n}\beta_ie_i+\beta_{2n+1}x,\qquad d(x)=\sum_{i=1}^{2n}\delta_ie_i+\delta_{2n+1}x.
\]
Recall that $[e_1,x]=e_1+\varepsilon e_{2n}$, $[e_i,x]=(i-n)e_i$ ($2\le i\le 2n-1$) and
$[e_{2n},x]=e_{2n}$. Consider the condition of derivation for the elements $e_2$ and $x$:
\begin{align*}
d([e_2,x])&=[d(e_2),x]+[e_2,d(x)]=\Big[\sum_{i=1}^{2n}\beta_ie_i+\beta_{2n+1}x,\ x\Big]+\Big[e_2,\sum_{i=1}^{2n}\delta_ie_i+\delta_{2n+1}x\Big]\\
&=\beta_1(e_1+\varepsilon e_{2n})+\sum_{i=2}^{2n-1}(i-n)\beta_ie_i+\beta_{2n}e_{2n}+\delta_1e_3+\delta_{2n-1}e_{2n}+(2-n)\delta_{2n+1}e_2.
\end{align*}
On the other hand $d([e_2,x])=(2-n)d(e_2)=(2-n)\sum_{i=1}^{2n}\beta_ie_i+(2-n)\beta_{2n+1}x$.
Comparing the coefficients of $x$, $e_1$, $e_2$, $e_3$, $e_i$ ($4\le i\le 2n-1$) and $e_{2n}$ we
obtain (recall $n\ge3$)
\[
\beta_{2n+1}=0,\quad\beta_1=0,\quad\delta_{2n+1}=0,\quad\delta_1=-\beta_3,\quad\beta_i=0\ (4\le i\le 2n-1),\quad\delta_{2n-1}=(1-n)\beta_{2n}.
\]
From the derivation property for the pair $e_2,e_1$ we have
\begin{align*}
d(e_3)&=[d(e_2),e_1]+[e_2,d(e_1)]=[\beta_2e_2+\beta_3e_3+\beta_{2n}e_{2n},e_1]+\Big[e_2,\sum_{i=1}^{2n}\alpha_ie_i+\alpha_{2n+1}x\Big]\\
&=(2-n)\alpha_{2n+1}e_2+(\alpha_1+\beta_2)e_3+\beta_3e_4+\alpha_{2n-1}e_{2n}.
\end{align*}
Now consider the condition of derivation for the elements $e_3$ and $x$. Since $[e_3,x]=(3-n)e_3$,
$[e_3,e_1]=e_4$ and $[e_3,e_{2n-2}]=-e_{2n}$,
\[
[d(e_3),x]+[e_3,d(x)]=(2-n)^2\alpha_{2n+1}e_2+(3-n)(\alpha_1+\beta_2)e_3+(4-n)\beta_3e_4+\alpha_{2n-1}e_{2n}+\delta_1e_4-\delta_{2n-2}e_{2n}.
\]
On the other hand
$d([e_3,x])=(3-n)d(e_3)=(3-n)\big((2-n)\alpha_{2n+1}e_2+(\alpha_1+\beta_2)e_3+\beta_3e_4+\alpha_{2n-1}e_{2n}\big)$.
Comparing the coefficients of $e_2$ and $e_{2n}$ we obtain $(2-n)\alpha_{2n+1}=0$, i.e.\
$\alpha_{2n+1}=0$, and $\delta_{2n-2}=(n-2)\alpha_{2n-1}$.

Hence $d(e_1),d(e_2)\in\QQ$, so $d|_{\QQ}$ is a derivation of $\QQ$, and by Lemma~\ref{lem:der-Q} we
get $\alpha_2=0$ and
\begin{gather*}
d(e_i)=\big((i-2)\alpha_1+\beta_2\big)e_i+\beta_3e_{i+1}+(-1)^{i-1}\alpha_{2n+2-i}e_{2n},\quad 3\le i\le 2n-2,\\
d(e_{2n-1})=\big((2n-3)\alpha_1+\beta_2\big)e_{2n-1}+\alpha_3e_{2n},\qquad d(e_{2n})=\big((2n-3)\alpha_1+2\beta_2\big)e_{2n}.
\end{gather*}
Now consider the condition of derivation for the elements $e_1$ and $x$:
\[
[d(e_1),x]+[e_1,d(x)]=\alpha_1(e_1+\varepsilon e_{2n})+\sum_{i=3}^{2n-1}(i-n)\alpha_ie_i+\alpha_{2n}e_{2n}-\sum_{i=2}^{2n-2}\delta_ie_{i+1}.
\]
On the other hand
$d([e_1,x])=d(e_1)+\varepsilon d(e_{2n})=\alpha_1e_1+\sum_{i=3}^{2n}\alpha_ie_i+\varepsilon\big((2n-3)\alpha_1+2\beta_2\big)e_{2n}$.
Comparing the coefficients of the basis elements we obtain
\[
\beta_2=(2-n)\alpha_1,\qquad\delta_{i-1}=(i-n-1)\alpha_i,\quad 3\le i\le 2n-1,
\]
that is, $\delta_i=(i-n)\alpha_{i+1}$ for $2\le i\le 2n-2$. In particular
$(i-2)\alpha_1+\beta_2=(i-n)\alpha_1$, $(2n-3)\alpha_1+\beta_2=(n-1)\alpha_1$ and
$(2n-3)\alpha_1+2\beta_2=\alpha_1$.

Finally we check the pairs $(e_i,x)$, $3\le i\le 2n$. For $3\le i\le 2n-2$,
\[
[d(e_i),x]+[e_i,d(x)]=(i-n)^2\alpha_1e_i+(i+1-n)\beta_3e_{i+1}+(-1)^{i-1}\alpha_{2n+2-i}e_{2n}+\delta_1e_{i+1}+(-1)^i\delta_{2n+1-i}e_{2n},
\]
and comparing with $(i-n)d(e_i)$ gives $\delta_{2n+1-i}=(n+1-i)\alpha_{2n+2-i}$, which is the
relation $\delta_j=(j-n)\alpha_{j+1}$ for $j=2n+1-i$. For $i=2n-1$,
\[
[d(e_{2n-1}),x]+[e_{2n-1},d(x)]=(n-1)^2\alpha_1e_{2n-1}+\alpha_3e_{2n}-\delta_2e_{2n},
\]
and comparing with $(n-1)d(e_{2n-1})$ gives $\delta_2=(2-n)\alpha_3$, again a known relation. For
$i=2n$ both sides equal $\alpha_1e_{2n}$. This proves the stated form; the free parameters are
$\alpha_1,\alpha_3,\dots,\alpha_{2n}$, $\beta_3$, $\beta_{2n}$ and $\delta_{2n}$.
\end{proof}

For the algebra $\rr(\lambda_5,\dots,\lambda_{2n-1})$ it is convenient to write the brackets with
$x$ in the form
\begin{equation}\label{eq:r3}
[e_1,x]=0,\qquad[e_j,x]=e_j+\sum_{k=2}^{\lfloor(2n-j)/2\rfloor}\lambda_{2k+1}e_{j+2k-1}\quad(2\le j\le 2n-1),\qquad[e_{2n},x]=2e_{2n},
\end{equation}
which is obtained from Theorem~\ref{thm:acg} by putting $j=2+i$. We write
$\Theta_\lambda(e_j)=[e_j,x]$ for $2\le j\le 2n-1$.

\begin{theorem}\label{thm:der-r3}
Let $n\ge3$ and $\lambda=(\lambda_5,\dots,\lambda_{2n-1})\in\C^{n-2}$. Any derivation $d$ of the
algebra $\rr(\lambda_5,\dots,\lambda_{2n-1})$ has the form
\begin{align*}
d(e_1)&=\alpha_1e_1+\sum_{i=3}^{2n-1}\alpha_ie_i,\qquad d(e_2)=\beta_2e_2+\sum_{k=1}^{n-1}\beta_{2k+1}e_{2k+1}+\beta_{2n}e_{2n},\\
d(e_i)&=\big((i-2)\alpha_1+\beta_2\big)e_i+\sum_{k=1}^{\lfloor(2n-i)/2\rfloor}\beta_{2k+1}e_{i+2k-1}+(-1)^{i-1}\alpha_{2n+2-i}e_{2n},\quad 3\le i\le 2n-1,\\
d(e_{2n})&=\big((2n-3)\alpha_1+2\beta_2\big)e_{2n},\\
d(x)&=\sum_{i=2}^{2n-2}\Big(\alpha_{i+1}+\sum_{k=2}^{\lfloor i/2\rfloor}\lambda_{2k+1}\alpha_{i+2-2k}\Big)e_i+\Big(\sum_{k=2}^{n-1}\lambda_{2k+1}\alpha_{2n+1-2k}-\beta_{2n}\Big)e_{2n-1}+\delta_{2n}e_{2n},
\end{align*}
where $\alpha_1=0$ if $\lambda\ne0$ \textup{(}and $\alpha_2=0$ in the inner sum\textup{)}. In
particular $\dim\Der(\rr(\lambda_5,\dots,\lambda_{2n-1}))=3n-1$ if $\lambda\ne0$ and
$\dim\Der(\rr(\lambda_5,\dots,\lambda_{2n-1}))=3n$ if $\lambda=0$.
\end{theorem}

\begin{proof}
Since the nilradical is invariant under derivations (Proposition~\ref{prop:nilrad}), we have
$d(\QQ)\subseteq\QQ$, so $d|_{\QQ}$ is given by Lemma~\ref{lem:der-Q}, and we put
$d(x)=\sum_{i=1}^{2n}\delta_ie_i+\delta_{2n+1}x$.

Consider the condition of derivation for the elements $e_1$ and $x$. Since $[e_1,x]=0$ and
$[e_1,e_i]=-e_{i+1}$ for $2\le i\le 2n-2$,
\[
0=[d(e_1),x]+[e_1,d(x)]=\sum_{i=3}^{2n-1}\alpha_i\Theta_\lambda(e_i)+2\alpha_{2n}e_{2n}-\sum_{i=2}^{2n-2}\delta_ie_{i+1}.
\]
The coefficient of $e_{2n}$ gives $\alpha_{2n}=0$. By \eqref{eq:r3}, the coefficient of $e_m$
($3\le m\le 2n-1$) in $\sum_i\alpha_i\Theta_\lambda(e_i)$ is
$\alpha_m+\sum_{k\ge2}\lambda_{2k+1}\alpha_{m+1-2k}$, the sum being over those $k$ with
$m+1-2k\ge3$. Hence
\[
\delta_i=\alpha_{i+1}+\sum_{k=2}^{\lfloor i/2\rfloor}\lambda_{2k+1}\alpha_{i+2-2k},\qquad 2\le i\le 2n-2
\]
(for $i<4$ the sum is empty).

Now consider the condition of derivation for the elements $e_j$ and $x$, $2\le j\le 2n-1$. Denote by
$g_j$ the coefficient of $e_{2n}$ in $d(e_j)$, i.e.\ $g_2=\beta_{2n}$ and
$g_j=(-1)^{j-1}\alpha_{2n+2-j}$ for $3\le j\le 2n-1$. On the one hand,
\[
d([e_j,x])=d(e_j)+\sum_k\lambda_{2k+1}d(e_{j+2k-1}).
\]
On the other hand, since $[e_j,e_1]=e_{j+1}$ (with $e_{2n}$ replaced by $0$ when $j=2n-1$) and
$[e_j,e_{2n+1-j}]=(-1)^je_{2n}$,
\[
[d(e_j),x]+[e_j,d(x)]=\Theta_\lambda\big(d(e_j)-g_je_{2n}\big)+2g_je_{2n}+\delta_1[e_j,e_1]+(-1)^j\delta_{2n+1-j}e_{2n}+\delta_{2n+1}\Theta_\lambda(e_j).
\]
In both expressions the terms involving $\beta_{2m+1}$ ($m\ge1$) produce, in the coefficient of
$e_{j+2k+2m-2}$, the same quantity $\lambda_{2k+1}\beta_{2m+1}$, so they cancel. The terms involving
the diagonal coefficients give, in the first expression,
$\sum_k\lambda_{2k+1}\big((j+2k-3)\alpha_1+\beta_2\big)e_{j+2k-1}$ and, in the second one,
$\big((j-2)\alpha_1+\beta_2\big)\sum_k\lambda_{2k+1}e_{j+2k-1}$. Hence, comparing the components in
$W=\spn\{e_2,\dots,e_{2n-1}\}$, we obtain
\begin{equation}\label{eq:r3-W}
\sum_k(2k-1)\lambda_{2k+1}\alpha_1e_{j+2k-1}=\delta_1[e_j,e_1]+\delta_{2n+1}\Theta_\lambda(e_j),\qquad 2\le j\le 2n-1.
\end{equation}
For $j=2n-1$ the left hand side and $[e_{2n-1},e_1]$ vanish, so $\delta_{2n+1}=0$. For $j=2n-2$ we
obtain $0=\delta_1e_{2n-1}$, so $\delta_1=0$. Then \eqref{eq:r3-W} for $j=2$ gives
$(2k-1)\lambda_{2k+1}\alpha_1=0$ for $2\le k\le n-1$; hence $\alpha_1=0$ if $\lambda\ne0$.
Conversely, if these relations hold, \eqref{eq:r3-W} is satisfied for all $j$.

Comparing the coefficients of $e_{2n}$ we obtain
\[
g_j+\sum_k\lambda_{2k+1}g_{j+2k-1}=2g_j+(-1)^j\delta_{2n+1-j},\qquad 2\le j\le 2n-1.
\]
For $j=2$ this gives
$\delta_{2n-1}=\sum_{k=2}^{n-1}\lambda_{2k+1}g_{2k+1}-g_2=\sum_{k=2}^{n-1}\lambda_{2k+1}\alpha_{2n+1-2k}-\beta_{2n}$.
For $3\le j\le 2n-1$ it gives
$\delta_{2n+1-j}=\alpha_{2n+2-j}+\sum_k\lambda_{2k+1}\alpha_{2n+3-j-2k}$, which, with $i=2n+1-j$, is
exactly the relation for $\delta_i$ obtained from the pair $e_1,x$; so nothing new arises. Finally,
for the pair $e_{2n},x$ both sides of \eqref{eq:derid} are equal to
$2((2n-3)\alpha_1+2\beta_2)e_{2n}$.

Collecting the relations we obtain the stated form. The free parameters are $\alpha_1$ (only if
$\lambda=0$), $\alpha_3,\dots,\alpha_{2n-1}$, the $n+1$ parameters
$\beta_2,\beta_3,\beta_5,\dots,\beta_{2n-1},\beta_{2n}$ and $\delta_{2n}$.
\end{proof}

\subsection{The algebras of codimension two}
The derivation algebras of $\snt$ and $\rrr$ are not needed for the description of their CPA
structures, which is taken from \cite{RA}; for completeness we determine them here.

\begin{proposition}\label{prop:complete}
Let $n\ge4$ for $\snt$ and $n\ge3$ for $\rrr$. The algebras $\snt$ and $\rrr$ have trivial centre,
and all their derivations are inner. In particular $\Der(\snt)=\ad(\snt)$ and $\Der(\rrr)=\ad(\rrr)$,
so that $\dim\Der(\snt)=n+2$ and $\dim\Der(\rrr)=2n+2$.
\end{proposition}

\begin{proof}
Let $R$ be one of the two algebras, $N$ its nilradical and $\mathfrak{h}=\spn\{x_1,x_2\}$, an abelian
subalgebra acting diagonally on $N$: $[e_i,x_a]=\mu_i(x_a)e_i$ with $\mu_i\in\mathfrak{h}^*$. In
$\snt$ we have $\mu_1=(1,0)$, $\mu_2=(0,1)$ and $\mu_i=(i-2,1)$ for $3\le i\le n$; in $\rrr$ we have
$\mu_1=(1,0)$, $\mu_i=(i,1)$ for $2\le i\le 2n-1$ and $\mu_{2n}=(2n+1,2)$, where $\mu=(\mu(x_1),\mu(x_2))$.
In both cases the weights $\mu_i$ are nonzero and pairwise distinct, and $\mu_1,\mu_2$ are linearly
independent.

\emph{The centre is trivial.} Let $z=h+u$ with $h\in\mathfrak{h}$, $u=\sum_iu_ie_i\in N$ be central.
Then $0=[z,x_a]=[u,x_a]=\sum_iu_i\mu_i(x_a)e_i$ for $a=1,2$, and since every $\mu_i\ne0$ we get
$u=0$. Then $0=[e_1,h]=\mu_1(h)e_1$ and $0=[e_2,h]=\mu_2(h)e_2$, and since $\mu_1,\mu_2$ form a basis
of $\mathfrak{h}^*$ we get $h=0$.

\emph{Every derivation is inner.} Let $d\in\Der(R)$. By Proposition~\ref{prop:nilrad},
$d(x_a)\in N$; write $d(x_a)=\sum_ic_{a,i}e_i$. Applying $d$ to $[x_1,x_2]=0$ gives
$0=[d(x_1),x_2]+[x_1,d(x_2)]=\sum_i\big(c_{1,i}\mu_i(x_2)-c_{2,i}\mu_i(x_1)\big)e_i$, so
$c_{1,i}\mu_i(x_2)=c_{2,i}\mu_i(x_1)$ for all $i$. Hence there is a unique $v=\sum_iv_ie_i\in N$
with $v_i\mu_i(x_a)=c_{a,i}$ for $a=1,2$ (take $v_i=c_{a,i}/\mu_i(x_a)$ for any $a$ with
$\mu_i(x_a)\ne0$), that is, $[v,x_a]=d(x_a)$. The derivation $d'=d-\ad_v$ satisfies $d'(x_a)=0$, so
$d'$ commutes with $\ad_{x_1}$ and $\ad_{x_2}$ on $N$ and therefore preserves the weight spaces
$\C e_i$, which are one-dimensional: $d'(e_i)=\gamma_ie_i$. Choose $h\in\mathfrak{h}$ with
$\mu_1(h)=-\gamma_1$ and $\mu_2(h)=-\gamma_2$. Then $d''=d'-\ad_h$ is a derivation vanishing on
$e_1$, $e_2$, $x_1$ and $x_2$; since $e_1,e_2$ generate $N$, $d''=0$. Thus $d=\ad_{v+h}$ is inner.

Consequently $\Der(R)=\ad(R)\cong R/Z(R)=R$, which gives the dimensions.
\end{proof}

\begin{remark}\label{rem:dims}
The dimensions of the derivation algebras obtained in this section are:
$\dim\Der(\sone(\beta))=n+2$ ($n+3$ for $\beta=1$), $\dim\Der(\stwo)=2n-1$,
$\dim\Der(\sthree)=n+2$, $\dim\Der(\sfour(\alpha))=2n-2$ ($\alpha\ne0$), $\dim\Der(\snt)=n+2$,
$\dim\Der(\rr(\lambda))=2n+2$ ($2n+3$ for $\lambda=2-n$), $\dim\Der(\rr(2-n,\varepsilon))=2n+2$,
$\dim\Der(\rr(\lambda_5,\dots,\lambda_{2n-1}))=3n-1$ ($3n$ for $\lambda=0$) and
$\dim\Der(\rrr)=2n+2$. For instance, in $\sone(\beta)$ the inner derivation $\ad_{e_1}$ corresponds to
$\beta_3=-1$ and all other parameters zero, and $-\ad_x$ corresponds to $\alpha_1=1$, $\beta_2=\beta$;
in $\rr(\lambda)$ the parameter $\beta_3$ corresponds to the inner derivation $-\ad_{e_1}$.
\end{remark}
\section{Commutative post-Lie algebra structures}\label{sec:cpa}

In this section we give the description of all CPA structures on the solvable Lie algebras with
naturally graded filiform nilradical. Throughout, $R$ is one of the algebras of
Theorems~\ref{thm:sw} and \ref{thm:acg} and $(R,\cdot,[-,-])$ is a CPA structure on $R$. For $y\in R$
we denote by
\[
d_y\colon R\to R,\qquad d_y(z)=y\cdot z,
\]
the operator of left multiplication (so $d_y=L_y$ in the notation of Lemma~\ref{lem:L}). By
\eqref{eq:der}, every $d_y$ is a derivation of $R$. Hence, for every basis element $y$ of $R$, the
derivation $d_y$ has the form described in Section~\ref{sec:der}; we denote its coefficients by the
same letters as in Section~\ref{sec:der}, with an additional first index indicating $y$. For
instance, $\alpha_{i,t}$ is the coefficient $\alpha_t$ of the derivation $d_{e_i}$, and
$\alpha_{x,t}$ is the coefficient $\alpha_t$ of $d_x$. The proofs consist of two steps.
\begin{description}
\item[Step 1] We use the commutativity \eqref{eq:comm} in the form $d_y(z)=y\cdot z=z\cdot y=d_z(y)$
for all pairs of basis elements $y,z$, and compare the coefficients of the basis elements. This
determines all products in terms of a small number of parameters.
\item[Step 2] We use the identity \eqref{eq:post}, $[y,z]\cdot w=y\cdot(z\cdot w)-z\cdot(y\cdot w)$,
for suitable triples $\{y,z,w\}$ of basis elements, and obtain the final restrictions on the
parameters.
\end{description}
In the statements of the theorems we list the nonzero products of basis elements up to
commutativity; all other products of basis elements are zero. The following lemma will be used to
verify that the structures obtained are indeed CPA structures.

\begin{lemma}\label{lem:top}
Let $R=N\oplus Q$ be one of the algebras of Theorems~\ref{thm:sw} and \ref{thm:acg}, where $Q=\C x$
or $Q=\spn\{x_1,x_2\}$, and let $e_{\rm top}$ denote $e_n$ \textup{(}respectively $e_{2n}$\textup{)},
so that $[e_{\rm top},x_a]=w_ae_{\rm top}$ for some $w_a\in\C$. Let $(c_{ab})$ be a symmetric matrix
with $c_{ab}w_c=c_{ac}w_b$ for all $a,b,c$. Then the product
\[
x_a\cdot x_b=c_{ab}\,e_{\rm top},\qquad N\cdot R=R\cdot N=0,
\]
is a CPA structure on $R$.
\end{lemma}

\begin{proof}
The product is commutative. For each $a$, the map $d_{x_a}$ vanishes on $N$ and sends $x_b$ to
$c_{ab}e_{\rm top}$. Since $[R,R]\subseteq N$ and $e_{\rm top}$ lies in the centre of $N$, the
identity \eqref{eq:derid} for $d_{x_a}$ holds on pairs $(u,v)$ with $u,v\in N$ (both sides vanish)
and on pairs $(u,x_b)$ with $u\in N$ (both sides equal $c_{ab}[u,e_{\rm top}]=0$); on the pair
$(x_b,x_c)$ it reads $0=c_{ab}[e_{\rm top},x_c]+c_{ac}[x_b,e_{\rm top}]=(c_{ab}w_c-c_{ac}w_b)e_{\rm top}$.
The maps $d_u$, $u\in N$, are zero. Finally, in \eqref{eq:post} the left hand side vanishes because
$[y,z]\in N$, and the right hand side vanishes because $z\cdot w,\ y\cdot w\in\C e_{\rm top}\subseteq N$.
\end{proof}

\subsection{CPA structures on the solvable Lie algebras with nilradical \texorpdfstring{$\nn$}{n(n,1)}}

\begin{theorem}\label{thm:cpa-s1}
Let $(\sone(\beta),\cdot,[-,-])$ be a nontrivial CPA structure on the Lie algebra $\sone(\beta)$,
$n\ge4$, $\beta\in\C$. Then the multiplication of $(\sone(\beta),\cdot)$ has the form
\[
x\cdot x=e_n
\]
with all other products of basis elements being zero.
\end{theorem}

\begin{proof}
For any element $y\in\sone(\beta)$ the operator $d_y$ is a derivation. Hence, by
Theorem~\ref{thm:der-s1}, for $1\le i\le n$ we have
\begin{align*}
d_{e_i}(e_1)&=\sum_{t=1}^{n}\alpha_{i,t}e_t,\qquad d_{e_i}(e_t)=\big((t-2)\alpha_{i,1}+\beta_{i,2}\big)e_t+\beta_{i,3}e_{t+1},\quad 2\le t\le n,\\
d_{e_i}(x)&=-\beta_{i,3}e_1+\sum_{t=2}^{n-1}(t-2+\beta)\alpha_{i,t+1}e_t+\delta_{i,n}e_n,
\end{align*}
and similarly
\begin{align*}
d_x(e_1)&=\sum_{t=1}^{n}\alpha_{x,t}e_t,\qquad d_x(e_t)=\big((t-2)\alpha_{x,1}+\beta_{x,2}\big)e_t+\beta_{x,3}e_{t+1},\quad 2\le t\le n,\\
d_x(x)&=-\beta_{x,3}e_1+\sum_{t=2}^{n-1}(t-2+\beta)\alpha_{x,t+1}e_t+\delta_{x,n}e_n,
\end{align*}
with the restrictions $(\beta-1)\alpha_{i,2}=(\beta-1)\alpha_{x,2}=0$, $1\le i\le n$.

\emph{Step 1.} It is known that $d_{e_i}(e_j)=e_i\cdot e_j=e_j\cdot e_i=d_{e_j}(e_i)$. For $i=1$,
$j=2$ we have
\[
\beta_{1,2}e_2+\beta_{1,3}e_3=\sum_{t=1}^{n}\alpha_{2,t}e_t.
\]
Comparing the coefficients of the basis elements we obtain
\[
\alpha_{2,1}=0,\qquad\alpha_{2,2}=\beta_{1,2},\qquad\alpha_{2,3}=\beta_{1,3},\qquad\alpha_{2,t}=0,\quad 4\le t\le n.
\]
For $i=1$ and $3\le j\le n$ we have
\[
\big((j-2)\alpha_{1,1}+\beta_{1,2}\big)e_j+\beta_{1,3}e_{j+1}=\sum_{t=1}^{n}\alpha_{j,t}e_t,
\]
whence
\[
\alpha_{j,j}=(j-2)\alpha_{1,1}+\beta_{1,2},\qquad\alpha_{j,j+1}=\beta_{1,3}\ (j\le n-1),\qquad\alpha_{j,t}=0,\quad t\ne j,j+1.
\]
In particular $\alpha_{i,1}=0$ for $2\le i\le n$. Therefore, for $2\le i<j\le n$ the equality
$d_{e_i}(e_j)=d_{e_j}(e_i)$ reads
\[
\beta_{i,2}e_j+\beta_{i,3}e_{j+1}=\beta_{j,2}e_i+\beta_{j,3}e_{i+1}.
\]
For $i=2$, $j=3$ this gives $\beta_{3,2}=0$, $\beta_{3,3}=\beta_{2,2}$ and $\beta_{2,3}=0$ (since
$e_4\ne0$), and for $i=2$, $4\le j\le n$ it gives $\beta_{j,2}=\beta_{j,3}=0$ and $\beta_{2,2}=0$.
Consequently
\[
\beta_{t,2}=\beta_{t,3}=0,\qquad 2\le t\le n,
\]
and then all the equalities $d_{e_i}(e_j)=d_{e_j}(e_i)$, $2\le i,j\le n$, hold.

It is known that $d_{e_1}(x)=e_1\cdot x=x\cdot e_1=d_x(e_1)$. We have
\[
-\beta_{1,3}e_1+\sum_{t=2}^{n-1}(t-2+\beta)\alpha_{1,t+1}e_t+\delta_{1,n}e_n=\sum_{t=1}^{n}\alpha_{x,t}e_t.
\]
Comparing the coefficients of the basis elements we obtain
\[
\alpha_{x,1}=-\beta_{1,3},\qquad\alpha_{x,t}=(t-2+\beta)\alpha_{1,t+1},\quad 2\le t\le n-1,\qquad\alpha_{x,n}=\delta_{1,n}.
\]
From $d_{e_2}(x)=d_x(e_2)$, using $\alpha_{2,3}=\beta_{1,3}$, $\alpha_{2,t}=0$ for $t\ge4$ and
$\beta_{2,3}=0$, we have
\[
\beta\beta_{1,3}e_2+\delta_{2,n}e_n=\beta_{x,2}e_2+\beta_{x,3}e_3,
\]
so that
\[
\beta_{x,2}=\beta\beta_{1,3},\qquad\beta_{x,3}=0,\qquad\delta_{2,n}=0.
\]
From $d_{e_j}(x)=d_x(e_j)$, $3\le j\le n$, using $\alpha_{j,j}=(j-2)\alpha_{1,1}+\beta_{1,2}$,
$\alpha_{j,j+1}=\beta_{1,3}$, $\beta_{j,3}=0$ and $\alpha_{x,1}=-\beta_{1,3}$, we have
\[
(j-3+\beta)\big((j-2)\alpha_{1,1}+\beta_{1,2}\big)e_{j-1}+(j-2+\beta)\beta_{1,3}e_j+\delta_{j,n}e_n=\big(-(j-2)+\beta\big)\beta_{1,3}e_j
\]
for $3\le j\le n-1$, and
$(n-3+\beta)((n-2)\alpha_{1,1}+\beta_{1,2})e_{n-1}+\delta_{n,n}e_n=(-(n-2)+\beta)\beta_{1,3}e_n$ for
$j=n$. Comparing the coefficients of $e_j$ for $j=3$ we get $2\beta_{1,3}=0$, i.e.\ $\beta_{1,3}=0$;
then
\[
(j-3+\beta)\big((j-2)\alpha_{1,1}+\beta_{1,2}\big)=0,\quad 3\le j\le n,\qquad\delta_{j,n}=0,\quad 3\le j\le n.
\]
Moreover, the restrictions $(\beta-1)\alpha_{2,2}=0$ and $(\beta-1)\alpha_{x,2}=0$ give
\[
(\beta-1)\beta_{1,2}=0,\qquad\beta(\beta-1)\alpha_{1,3}=0.
\]
We show that $\alpha_{1,1}=\beta_{1,2}=0$. If $\beta\ne1$, then $\beta_{1,2}=0$; since the numbers
$j-3+\beta$ for $j=3,4$ are $\beta$ and $\beta+1$, at least one of them is nonzero, and the
corresponding equation gives $(j-2)\alpha_{1,1}=0$, i.e.\ $\alpha_{1,1}=0$. If $\beta=1$, the
equations for $j=3,4$ read $\alpha_{1,1}+\beta_{1,2}=0$ and $2(2\alpha_{1,1}+\beta_{1,2})=0$, whence
$\alpha_{1,1}=\beta_{1,2}=0$.

Consequently $d_{e_i}(e_j)=0$ for $i\ge2$, $j\ge1$ and $d_{e_i}(x)=0$ for $i\ge2$,
$\alpha_{x,1}=\beta_{x,2}=\beta_{x,3}=0$, and we obtain
\begin{align*}
e_1\cdot e_1&=\sum_{t=2}^{n}\alpha_{1,t}e_t,\qquad e_1\cdot x=\sum_{t=2}^{n-1}(t-2+\beta)\alpha_{1,t+1}e_t+\delta_{1,n}e_n,\\
x\cdot x&=\sum_{t=2}^{n-2}(t-2+\beta)(t-1+\beta)\alpha_{1,t+2}e_t+(n-3+\beta)\delta_{1,n}e_{n-1}+\delta_{x,n}e_n,
\end{align*}
with the restrictions $(\beta-1)\alpha_{1,2}=0$, $\beta(\beta-1)\alpha_{1,3}=0$; all other products
are equal to zero.

\emph{Step 2.} Now we write the identity \eqref{eq:post} for the triples $\{e_1,x,e_1\}$ and
$\{e_1,x,x\}$. Since $[e_1,x]=e_1$, $e_1\cdot x,\ e_1\cdot e_1\in V=\spn\{e_2,\dots,e_n\}$ and
$e_1\cdot V=x\cdot V=0$, we get
\begin{align*}
e_1\cdot e_1&=[e_1,x]\cdot e_1=e_1\cdot(x\cdot e_1)-x\cdot(e_1\cdot e_1)=0,\\
e_1\cdot x&=[e_1,x]\cdot x=e_1\cdot(x\cdot x)-x\cdot(e_1\cdot x)=0.
\end{align*}
Hence $\alpha_{1,t}=0$ for $2\le t\le n$ and $\delta_{1,n}=0$, and we obtain
$x\cdot x=\delta_{x,n}e_n$. We have $\delta_{x,n}\ne0$, the map $e_1\mapsto e_1$,
$e_i\mapsto\delta_{x,n}e_i$, $x\mapsto x$ is an automorphism of $\sone(\beta)$
(Lemma~\ref{lem:aut}), and in the new basis $x'\cdot x'=\delta_{x,n}e_n=e'_n$.
\end{proof}

\begin{theorem}\label{thm:cpa-s2}
Let $(\stwo,\cdot,[-,-])$ be a CPA structure on the Lie algebra $\stwo$, $n\ge4$. Then there exist
$s\in\{0,1\}$ and $\alpha_{1,4},\dots,\alpha_{1,n},\delta_{1,n},\delta_{x,n}\in\C$ such that the
multiplication of $(\stwo,\cdot)$ has the form
\[
\begin{cases}
e_1\cdot e_1=\displaystyle\sum_{t=4}^{n}\alpha_{1,t}e_t,\qquad e_1\cdot e_j=-s\,e_{j+1},\quad 2\le j\le n-1,\\[2mm]
e_1\cdot x=\displaystyle\sum_{t=3}^{n-1}\alpha_{1,t+1}e_t+\delta_{1,n}e_n,\qquad e_i\cdot x=-s\,e_i,\quad 2\le i\le n,\\[2mm]
x\cdot x=\displaystyle\sum_{t=2}^{n-2}\alpha_{1,t+2}e_t+\delta_{1,n}e_{n-1}+\delta_{x,n}e_n.
\end{cases}
\]
We denote these structures by $\mathcal{L}_1$ \textup{(}$s=0$\textup{)} and $\mathcal{L}_2$
\textup{(}$s=1$\textup{)}. Conversely, all these products are CPA structures on $\stwo$.
\end{theorem}

\begin{proof}
By Theorem~\ref{thm:der-s2}, for $1\le i\le n$ we have
\begin{align*}
d_{e_i}(e_1)&=\alpha_{i,1}e_1+\sum_{t=3}^{n}\alpha_{i,t}e_t,\qquad d_{e_i}(e_t)=\big((t-2)\alpha_{i,1}+\beta_{i,2}\big)e_t+\sum_{j=t+1}^{n}\beta_{i,j-t+2}e_j,\quad 2\le t\le n,\\
d_{e_i}(x)&=\sum_{t=2}^{n-1}\alpha_{i,t+1}e_t+\delta_{i,n}e_n,
\end{align*}
and the same formulas hold for $d_x$ with the first index $x$.

\emph{Step 1.} Considering the property $d_{e_1}(e_2)=e_1\cdot e_2=e_2\cdot e_1=d_{e_2}(e_1)$:
\[
\sum_{t=2}^{n}\beta_{1,t}e_t=\alpha_{2,1}e_1+\sum_{t=3}^{n}\alpha_{2,t}e_t.
\]
Comparing the coefficients of the basis elements we obtain
\[
\alpha_{2,1}=0,\qquad\beta_{1,2}=0,\qquad\alpha_{2,t}=\beta_{1,t},\quad 3\le t\le n.
\]
Considering the property $d_{e_1}(e_j)=d_{e_j}(e_1)$ for $3\le j\le n$:
\[
\alpha_{j,1}e_1+\sum_{t=3}^{n}\alpha_{j,t}e_t=(j-2)\alpha_{1,1}e_j+\sum_{t=j+1}^{n}\beta_{1,t-j+2}e_t,
\]
we obtain
\[
\alpha_{j,1}=0,\qquad\alpha_{j,t}=0\ (3\le t\le j-1),\qquad\alpha_{j,j}=(j-2)\alpha_{1,1},\qquad\alpha_{j,t}=\beta_{1,t-j+2}\ (j+1\le t\le n).
\]
Considering the property $d_{e_2}(e_j)=d_{e_j}(e_2)$ for $3\le j\le n$ (recall
$\alpha_{2,1}=\alpha_{j,1}=0$):
\[
\sum_{t=2}^{n}\beta_{j,t}e_t=\beta_{2,2}e_j+\sum_{t=j+1}^{n}\beta_{2,t-j+2}e_t,
\]
we obtain
\[
\beta_{j,j}=\beta_{2,2},\qquad\beta_{j,t}=0\ (2\le t\le j-1),\qquad\beta_{j,t}=\beta_{2,t-j+2}\ (j+1\le t\le n).
\]
With these relations, for $2\le i,j\le n$ we get
\[
d_{e_i}(e_j)=\beta_{2,2}e_{i+j-2}+\sum_{t=i+j-1}^{n}\beta_{2,t-i-j+4}e_t,
\]
which is symmetric in $i$ and $j$; hence all the equalities $d_{e_i}(e_j)=d_{e_j}(e_i)$,
$2\le i,j\le n$, hold.

Considering the property $d_{e_1}(x)=d_x(e_1)$:
\[
\sum_{t=2}^{n-1}\alpha_{1,t+1}e_t+\delta_{1,n}e_n=\alpha_{x,1}e_1+\sum_{t=3}^{n}\alpha_{x,t}e_t,
\]
we obtain
\[
\alpha_{x,1}=0,\qquad\alpha_{1,3}=0,\qquad\alpha_{x,t}=\alpha_{1,t+1}\ (3\le t\le n-1),\qquad\alpha_{x,n}=\delta_{1,n}.
\]
Considering the property $d_{e_2}(x)=d_x(e_2)$:
\[
\sum_{t=2}^{n-1}\beta_{1,t+1}e_t+\delta_{2,n}e_n=\sum_{t=2}^{n}\beta_{x,t}e_t,
\]
we obtain
\[
\beta_{x,t}=\beta_{1,t+1}\ (2\le t\le n-1),\qquad\beta_{x,n}=\delta_{2,n}.
\]
Considering the property $d_{e_i}(x)=d_x(e_i)$ for $3\le i\le n$:
\[
(i-2)\alpha_{1,1}e_{i-1}+\sum_{t=i}^{n-1}\beta_{1,t-i+3}e_t+\delta_{i,n}e_n=\sum_{t=i}^{n}\beta_{1,t-i+3}e_t,
\]
we obtain
\[
\alpha_{1,1}=0,\qquad\delta_{i,n}=\beta_{1,n-i+3},\quad 3\le i\le n.
\]
Thus we obtain
\begin{gather*}
e_1\cdot e_1=\sum_{t=4}^{n}\alpha_{1,t}e_t,\qquad e_1\cdot e_j=\sum_{t=j+1}^{n}\beta_{1,t-j+2}e_t,\quad 2\le j\le n-1,\\
e_i\cdot e_j=\beta_{2,2}e_{i+j-2}+\sum_{t=i+j-1}^{n}\beta_{2,t-i-j+4}e_t,\quad 2\le i\le j\le n,\\
e_1\cdot x=\sum_{t=3}^{n-1}\alpha_{1,t+1}e_t+\delta_{1,n}e_n,\qquad e_2\cdot x=\sum_{t=2}^{n-1}\beta_{1,t+1}e_t+\delta_{2,n}e_n,\\
e_i\cdot x=\sum_{t=i}^{n}\beta_{1,t-i+3}e_t,\quad 3\le i\le n,\qquad x\cdot x=\sum_{t=2}^{n-2}\alpha_{1,t+2}e_t+\delta_{1,n}e_{n-1}+\delta_{x,n}e_n.
\end{gather*}

\emph{Step 2.} Considering the identity \eqref{eq:post} for the triple $\{e_2,x,e_3\}$, we have
\begin{align*}
[e_2,x]\cdot e_3&=e_2\cdot(x\cdot e_3)-x\cdot(e_2\cdot e_3)=e_2\cdot\Big(\sum_{i=3}^{n}\beta_{1,i}e_i\Big)-x\cdot\Big(\beta_{2,2}e_3+\sum_{i=4}^{n}\beta_{2,i-1}e_i\Big)\\
&=\sum_{i=3}^{n}\beta_{1,i}\Big(\beta_{2,2}e_i+\sum_{t=i+1}^{n}\beta_{2,t-i+2}e_t\Big)-\beta_{2,2}\sum_{t=3}^{n}\beta_{1,t}e_t-\sum_{i=4}^{n}\beta_{2,i-1}\sum_{t=i}^{n}\beta_{1,t-i+3}e_t\\
&=\sum_{t=4}^{n}\sum_{i=3}^{t-1}\beta_{1,i}\beta_{2,t-i+2}e_t-\sum_{t=4}^{n}\sum_{i=3}^{t-1}\beta_{2,i}\beta_{1,t-i+2}e_t=0,
\end{align*}
where in the last step we substituted $i\mapsto i+1$ in the second double sum and then
$i\mapsto t-i+2$. On the other hand,
\[
[e_2,x]\cdot e_3=e_2\cdot e_3=\beta_{2,2}e_3+\sum_{t=4}^{n}\beta_{2,t-1}e_t.
\]
Comparing the coefficients of the basis elements we obtain
\[
\beta_{2,t}=0,\qquad 2\le t\le n-1.
\]
Now $e_i\cdot e_j=0$ for $2\le i,j\le n$ except $e_2\cdot e_2=\beta_{2,n}e_n$. Considering the
identity for the triple $\{e_2,x,e_1\}$:
\[
[e_2,x]\cdot e_1=e_2\cdot(x\cdot e_1)-x\cdot(e_2\cdot e_1)=e_2\cdot\Big(\sum_{t=3}^{n-1}\alpha_{1,t+1}e_t+\delta_{1,n}e_n\Big)-x\cdot\sum_{i=3}^{n}\beta_{1,i}e_i
=-\sum_{t=3}^{n}\sum_{i=3}^{t}\beta_{1,i}\beta_{1,t-i+3}e_t.
\]
On the other hand,
\[
[e_2,x]\cdot e_1=e_2\cdot e_1=\sum_{t=3}^{n}\beta_{1,t}e_t.
\]
Comparing the coefficients of $e_3$ we get $\beta_{1,3}+\beta_{1,3}^2=0$, so
$\beta_{1,3}\in\{0,-1\}$. Comparing the coefficients of $e_t$, $4\le t\le n$, we get
\[
(1+2\beta_{1,3})\beta_{1,t}=-\sum_{i=4}^{t-1}\beta_{1,i}\beta_{1,t-i+3},
\]
and since $1+2\beta_{1,3}=\pm1\ne0$, induction on $t$ gives $\beta_{1,t}=0$ for $4\le t\le n$. Hence
$e_1\cdot e_j=\beta_{1,3}e_{j+1}$, $e_i\cdot x=\beta_{1,3}e_i$ for $3\le i\le n$, and
$e_2\cdot x=\beta_{1,3}e_2+\delta_{2,n}e_n$.

For the triple $\{e_2,x,e_2\}$ we have
$\beta_{2,n}e_n=e_2\cdot e_2=[e_2,x]\cdot e_2=e_2\cdot(x\cdot e_2)-x\cdot(e_2\cdot e_2)
=e_2\cdot(\beta_{1,3}e_2+\delta_{2,n}e_n)-\beta_{2,n}x\cdot e_n=\beta_{1,3}\beta_{2,n}e_n-\beta_{2,n}\beta_{1,3}e_n=0$,
so $\beta_{2,n}=0$. For the triple $\{e_2,x,x\}$ we have, since $e_2\cdot V=0$,
\[
\beta_{1,3}e_2+\delta_{2,n}e_n=e_2\cdot x=[e_2,x]\cdot x=e_2\cdot(x\cdot x)-x\cdot(e_2\cdot x)=-\beta_{1,3}(\beta_{1,3}e_2+\delta_{2,n}e_n)-\delta_{2,n}\beta_{1,3}e_n,
\]
so $(1+2\beta_{1,3})\delta_{2,n}=0$, i.e.\ $\delta_{2,n}=0$. Finally, for the triple $\{e_1,x,x\}$ we
have $[e_1,x]=0$ and
\[
e_1\cdot(x\cdot x)-x\cdot(e_1\cdot x)=\beta_{1,3}\Big(\sum_{t=2}^{n-2}\alpha_{1,t+2}e_{t+1}+\delta_{1,n}e_n\Big)-\beta_{1,3}\Big(\sum_{t=3}^{n-1}\alpha_{1,t+1}e_t+\delta_{1,n}e_n\Big)=0,
\]
so no new restriction arises. Putting $s=-\beta_{1,3}\in\{0,1\}$ we obtain the products of the
theorem.

Conversely, these products are CPA structures; this is the case $\alpha=0$ of
Corollary~\ref{cor:uniform} below.
\end{proof}

\begin{theorem}\label{thm:cpa-s3}
Let $(\sthree,\cdot,[-,-])$ be a nontrivial CPA structure on the Lie algebra $\sthree$, $n\ge4$.
Then the multiplication of $(\sthree,\cdot)$ has the form
\[
x\cdot x=e_n
\]
with all other products of basis elements being zero.
\end{theorem}

\begin{proof}
By Theorem~\ref{thm:der-s3}, for $1\le i\le n$ we have
\begin{align*}
d_{e_i}(e_1)&=\sum_{t=1}^{n}\alpha_{i,t}e_t,\qquad d_{e_i}(e_t)=(t-1)\alpha_{i,1}e_t+\beta_{i,3}e_{t+1},\quad 2\le t\le n,\\
d_{e_i}(x)&=-\beta_{i,3}e_1+(\alpha_{i,3}-\beta_{i,3})e_2+\sum_{t=3}^{n-1}(t-1)\alpha_{i,t+1}e_t+\delta_{i,n}e_n,
\end{align*}
and the same formulas hold for $d_x$.

\emph{Step 1.} It is known that $d_{e_i}(e_1)=d_{e_1}(e_i)$. For $2\le i\le n$ we have
\[
\sum_{t=1}^{n}\alpha_{i,t}e_t=(i-1)\alpha_{1,1}e_i+\beta_{1,3}e_{i+1}.
\]
Comparing the coefficients of the basis elements we obtain
\[
\alpha_{i,i}=(i-1)\alpha_{1,1},\qquad\alpha_{i,i+1}=\beta_{1,3}\ (i\le n-1),\qquad\alpha_{i,t}=0\ (t\ne i,i+1),\quad 2\le i\le n.
\]
In particular $\alpha_{i,1}=0$ for $i\ge2$. For $2\le i<j\le n$ the equality
$d_{e_i}(e_j)=d_{e_j}(e_i)$ reads $\beta_{i,3}e_{j+1}=\beta_{j,3}e_{i+1}$.

Similarly, from $d_{e_1}(x)=d_x(e_1)$ we have
\[
\sum_{t=1}^{n}\alpha_{x,t}e_t=-\beta_{1,3}e_1+(\alpha_{1,3}-\beta_{1,3})e_2+\sum_{t=3}^{n-1}(t-1)\alpha_{1,t+1}e_t+\delta_{1,n}e_n,
\]
and comparing the coefficients we obtain
\[
\alpha_{x,1}=-\beta_{1,3},\qquad\alpha_{x,2}=\alpha_{1,3}-\beta_{1,3},\qquad\alpha_{x,t}=(t-1)\alpha_{1,t+1}\ (3\le t\le n-1),\qquad\alpha_{x,n}=\delta_{1,n}.
\]
From the equality $d_{e_i}(x)=d_x(e_i)$ for $2\le i\le n$ we have
\[
(i-1)\alpha_{x,1}e_i+\beta_{x,3}e_{i+1}=-\beta_{i,3}e_1+(\alpha_{i,3}-\beta_{i,3})e_2+\sum_{t=3}^{n-1}(t-1)\alpha_{i,t+1}e_t+\delta_{i,n}e_n.
\]
For $i=2$ (where $\alpha_{2,3}=\beta_{1,3}$ and $\alpha_{2,t+1}=0$ for $t\ge3$) this reads
$-\beta_{1,3}e_2+\beta_{x,3}e_3=-\beta_{2,3}e_1+(\beta_{1,3}-\beta_{2,3})e_2+\delta_{2,n}e_n$, which
gives $\beta_{2,3}=0$, $\beta_{1,3}=0$, $\beta_{x,3}=0$ and $\delta_{2,n}=0$. Hence $\alpha_{x,1}=0$
and $\alpha_{i,i+1}=0$. For $i=3$ (where $\alpha_{3,3}=2\alpha_{1,1}$) we get
$0=-\beta_{3,3}e_1+(2\alpha_{1,1}-\beta_{3,3})e_2+\delta_{3,n}e_n$, so $\beta_{3,3}=0$,
$\alpha_{1,1}=0$ and $\delta_{3,n}=0$. For $4\le i\le n$ we get
$0=-\beta_{i,3}(e_1+e_2)+(i-2)\alpha_{i,i}e_{i-1}+\delta_{i,n}e_n$, so $\beta_{i,3}=\delta_{i,n}=0$.
Thus we derive
\[
\alpha_{1,1}=\alpha_{x,1}=\beta_{1,3}=\beta_{x,3}=0,\qquad\beta_{i,3}=\delta_{i,n}=0,\quad 2\le i\le n,
\]
and therefore $d_{e_i}=0$ for $2\le i\le n$ and
\begin{gather*}
e_1\cdot e_1=\sum_{t=2}^{n}\alpha_{1,t}e_t,\qquad e_1\cdot x=\sum_{t=2}^{n-1}(t-1)\alpha_{1,t+1}e_t+\delta_{1,n}e_n,\\
x\cdot x=\sum_{t=2}^{n-2}(t-1)t\,\alpha_{1,t+2}e_t+(n-2)\delta_{1,n}e_{n-1}+\delta_{x,n}e_n.
\end{gather*}
Here we used $x\cdot x=d_x(x)=\alpha_{x,3}e_2+\sum_{t=3}^{n-1}(t-1)\alpha_{x,t+1}e_t+\delta_{x,n}e_n$
with $\alpha_{x,t+1}=t\,\alpha_{1,t+2}$ for $t\le n-2$ and $\alpha_{x,n}=\delta_{1,n}$.

\emph{Step 2.} Considering the identity \eqref{eq:post} for the triples $\{e_1,x,e_1\}$ and
$\{e_1,x,x\}$ and using $[e_1,x]=e_1+e_2$, $e_2\cdot R=0$, $e_1\cdot V=x\cdot V=0$ with
$V=\spn\{e_2,\dots,e_n\}$, we obtain
\begin{align*}
e_1\cdot e_1&=(e_1+e_2)\cdot e_1=[e_1,x]\cdot e_1=e_1\cdot(x\cdot e_1)-x\cdot(e_1\cdot e_1)=0,\\
e_1\cdot x&=(e_1+e_2)\cdot x=[e_1,x]\cdot x=e_1\cdot(x\cdot x)-x\cdot(e_1\cdot x)=0.
\end{align*}
Hence $\alpha_{1,t}=0$ for $2\le t\le n$ and $\delta_{1,n}=0$, so $x\cdot x=\delta_{x,n}e_n$. Putting
$\theta=\delta_{x,n}$ we obtain the stated product. The converse follows from Lemma~\ref{lem:top}.
Finally, the map $e_1\mapsto se_1$, $e_i\mapsto s^{i-1}e_i$, $x\mapsto x$ is an automorphism of
$\sthree$ (Lemma~\ref{lem:aut}(ii)); indeed $[se_1,x]=se_1+se_2$ and $[s^{i-1}e_i,se_1]=s^ie_{i+1}$.
Choosing $s$ with $s^{n-1}=\theta$, in the new basis $x'\cdot x'=\theta e_n=s^{n-1}e_n=e'_n$.
\end{proof}
\begin{theorem}\label{thm:cpa-s4}
Let $(\sfour(\alpha),\cdot,[-,-])$ be a CPA structure on the Lie algebra $\sfour(\alpha)$, $n\ge4$,
$(\alpha_3,\dots,\alpha_{n-1})\ne(0,\dots,0)$. Then there exist $s\in\{0,1\}$ and
$a_{1,4},\dots,a_{1,n},c_{1,n},c_{x,n}\in\C$ such that the multiplication of $(\sfour(\alpha),\cdot)$
has the form
\[
\begin{cases}
e_1\cdot e_1=\displaystyle\sum_{t=4}^{n}a_{1,t}e_t,\qquad e_1\cdot e_i=-s\,e_{i+1},\quad 2\le i\le n-1,\\[2mm]
e_1\cdot x=\displaystyle\sum_{j=3}^{n-1}\Big(a_{1,j+1}+\sum_{t=3}^{j-2}\alpha_ta_{1,j-t+2}\Big)e_j+c_{1,n}e_n,\\[2mm]
e_i\cdot x=-s\Big(e_i+\displaystyle\sum_{j=i+2}^{n}\alpha_{j-i+1}e_j\Big),\quad 2\le i\le n,\\[2mm]
x\cdot x=a_{1,4}e_2+\displaystyle\sum_{j=3}^{n-2}\Big(a_{1,j+2}+\sum_{t=3}^{j-1}\alpha_t\Big(2a_{1,j-t+3}+\sum_{r=3}^{j-t}\alpha_ra_{1,j-t-r+4}\Big)\Big)e_j\\[2mm]
\qquad\qquad+\Big(c_{1,n}+\displaystyle\sum_{t=3}^{n-2}\alpha_t\Big(a_{1,n-t+2}+\sum_{r=3}^{n-t-1}\alpha_ra_{1,n-t-r+3}\Big)\Big)e_{n-1}+c_{x,n}e_n.
\end{cases}
\]
We denote these structures by $\mathcal{L}_1$ \textup{(}$s=0$\textup{)} and $\mathcal{L}_2$
\textup{(}$s=1$\textup{)}. Conversely, all these products are CPA structures on $\sfour(\alpha)$.
\end{theorem}

\begin{proof}
Let us consider a CPA structure on $\sfour(\alpha)$. For any $y\in\sfour(\alpha)$ the operator $d_y$
is a derivation. Hence, by Theorem~\ref{thm:der-s4}, we have
\begin{itemize}
\item for $e_i$, $1\le i\le n$:
\begin{align*}
d_{e_i}(e_1)&=\sum_{t=3}^{n}a_{i,t}e_t,\qquad d_{e_i}(e_j)=b_{i,2}e_j+\sum_{t=j+1}^{n}b_{i,t-j+2}e_t,\quad 2\le j\le n,\\
d_{e_i}(x)&=a_{i,3}e_2+\sum_{j=3}^{n-1}\Big(a_{i,j+1}+\sum_{t=3}^{j-1}\alpha_ta_{i,j-t+2}\Big)e_j+c_{i,n}e_n;
\end{align*}
\item for $x$:
\begin{align*}
d_x(e_1)&=\sum_{t=3}^{n}a_{x,t}e_t,\qquad d_x(e_j)=b_{x,2}e_j+\sum_{t=j+1}^{n}b_{x,t-j+2}e_t,\quad 2\le j\le n,\\
d_x(x)&=a_{x,3}e_2+\sum_{j=3}^{n-1}\Big(a_{x,j+1}+\sum_{t=3}^{j-1}\alpha_ta_{x,j-t+2}\Big)e_j+c_{x,n}e_n.
\end{align*}
\end{itemize}

\emph{Step 1.} By considering the equality $d_{e_i}(e_1)=e_i\cdot e_1=e_1\cdot e_i=d_{e_1}(e_i)$
for $2\le i\le n$ we have
\[
\sum_{t=3}^{n}a_{i,t}e_t=b_{1,2}e_i+\sum_{t=i+1}^{n}b_{1,t-i+2}e_t.
\]
From this (for $i=2$, comparing the coefficients of $e_2$) we conclude
\[
b_{1,2}=0,\qquad a_{i,t}=0\ (3\le t\le i),\qquad a_{i,t}=b_{1,t-i+2}\ (i+1\le t\le n),\qquad 2\le i\le n.
\]
Now consider the property $d_{e_i}(e_j)=d_{e_j}(e_i)$ for $2\le i,j\le n$:
\[
b_{i,2}e_j+\sum_{t=j+1}^{n}b_{i,t-j+2}e_t=b_{j,2}e_i+\sum_{t=i+1}^{n}b_{j,t-i+2}e_t.
\]
Taking $i=2$ and $3\le j\le n$, and comparing the coefficients of the basis elements, we obtain
\[
b_{j,j}=b_{2,2},\qquad b_{j,t}=0\ (2\le t\le j-1),\qquad b_{j,t}=b_{2,t-j+2}\ (j+1\le t\le n),\qquad 3\le j\le n.
\]
Then, as in the proof of Theorem~\ref{thm:cpa-s2},
$d_{e_i}(e_j)=b_{2,2}e_{i+j-2}+\sum_{t=i+j-1}^{n}b_{2,t-i-j+4}e_t$ for all $2\le i,j\le n$, which is
symmetric in $i,j$.

From the equality $d_{e_1}(x)=e_1\cdot x=x\cdot e_1=d_x(e_1)$ we have
\[
a_{1,3}e_2+\sum_{t=3}^{n-1}\Big(a_{1,t+1}+\sum_{r=3}^{t-1}\alpha_ra_{1,t-r+2}\Big)e_t+c_{1,n}e_n=\sum_{t=3}^{n}a_{x,t}e_t.
\]
From this we conclude
\[
a_{1,3}=0,\qquad a_{x,n}=c_{1,n},\qquad a_{x,t}=a_{1,t+1}+\sum_{r=3}^{t-2}\alpha_ra_{1,t-r+2},\quad 3\le t\le n-1,
\]
where we used $a_{1,3}=0$ to drop the term with $r=t-1$.

From the equality $d_{e_i}(x)=e_i\cdot x=x\cdot e_i=d_x(e_i)$, $2\le i\le n$, we have
\[
a_{i,3}e_2+\sum_{t=3}^{n-1}\Big(a_{i,t+1}+\sum_{r=3}^{t-1}\alpha_ra_{i,t-r+2}\Big)e_t+c_{i,n}e_n=b_{x,2}e_i+\sum_{t=i+1}^{n}b_{x,t-i+2}e_t.
\]
For $i=2$, using $a_{2,t}=b_{1,t}$ ($t\ge3$), we conclude
\[
b_{x,2}=b_{1,3},\qquad b_{x,t}=b_{1,t+1}+\sum_{r=3}^{t-1}\alpha_rb_{1,t-r+2}\ (3\le t\le n-1),\qquad b_{x,n}=c_{2,n}.
\]
For $3\le i\le n$, using $a_{i,t}=0$ for $t\le i$ and $a_{i,t}=b_{1,t-i+2}$ for $t>i$, the left hand
side equals
$\sum_{j=i}^{n-1}\big(b_{1,j-i+3}+\sum_{r=3}^{j-i+1}\alpha_rb_{1,j-i-r+4}\big)e_j+c_{i,n}e_n$, and the
right hand side equals $b_{1,3}e_i+\sum_{t=i+1}^{n}b_{x,t-i+2}e_t$; by the formula for $b_{x,t}$, the
coefficients of $e_j$, $i\le j\le n-1$, coincide, and comparing the coefficients of $e_n$ we conclude
\[
c_{i,n}=b_{1,n-i+3}+\sum_{r=3}^{n-i+1}\alpha_rb_{1,n-i-r+4},\qquad 3\le i\le n.
\]
Thus we obtain
\begin{gather*}
e_1\cdot e_1=\sum_{t=4}^{n}a_{1,t}e_t,\qquad e_1\cdot e_i=\sum_{t=i+1}^{n}b_{1,t-i+2}e_t,\quad 2\le i\le n-1,\\
e_i\cdot e_j=b_{2,2}e_{i+j-2}+\sum_{t=i+j-1}^{n}b_{2,t-i-j+4}e_t,\quad 2\le i\le j\le n,\\
e_1\cdot x=\sum_{j=3}^{n-1}\Big(a_{1,j+1}+\sum_{t=3}^{j-2}\alpha_ta_{1,j-t+2}\Big)e_j+c_{1,n}e_n,\\
e_2\cdot x=b_{1,3}e_2+\sum_{j=3}^{n-1}\Big(b_{1,j+1}+\sum_{t=3}^{j-1}\alpha_tb_{1,j-t+2}\Big)e_j+c_{2,n}e_n,\\
e_i\cdot x=\sum_{j=i}^{n}\Big(b_{1,j-i+3}+\sum_{t=3}^{j-i+1}\alpha_tb_{1,j-i-t+4}\Big)e_j,\quad 3\le i\le n,
\end{gather*}
and $x\cdot x=d_x(x)=a_{x,3}e_2+\sum_{j=3}^{n-1}\big(a_{x,j+1}+\sum_{t=3}^{j-1}\alpha_ta_{x,j-t+2}\big)e_j+c_{x,n}e_n$.
Substituting the expressions for $a_{x,t}$ we get, for $3\le j\le n-2$,
\[
a_{x,j+1}+\sum_{t=3}^{j-1}\alpha_ta_{x,j-t+2}=a_{1,j+2}+\sum_{t=3}^{j-1}\alpha_ta_{1,j-t+3}+\sum_{t=3}^{j-1}\alpha_t\Big(a_{1,j-t+3}+\sum_{r=3}^{j-t}\alpha_ra_{1,j-t-r+4}\Big),
\]
while for $j=n-1$ we have $a_{x,n}=c_{1,n}$; this gives the formula for $x\cdot x$ stated in the
theorem (and $a_{x,3}=a_{1,4}$).

\emph{Step 2.} Considering the identity \eqref{eq:post} for the triple $\{e_1,e_2,e_2\}$:
\begin{align*}
[e_1,e_2]\cdot e_2&=e_1\cdot(e_2\cdot e_2)-e_2\cdot(e_1\cdot e_2)=e_1\cdot\Big(b_{2,2}e_2+\sum_{i=3}^{n}b_{2,i}e_i\Big)-e_2\cdot\Big(\sum_{i=3}^{n}b_{1,i}e_i\Big)\\
&=b_{2,2}\sum_{i=3}^{n}b_{1,i}e_i+\sum_{i=3}^{n}b_{2,i}\sum_{t=i+1}^{n}b_{1,t-i+2}e_t-\sum_{i=3}^{n}b_{1,i}\Big(b_{2,2}e_i+\sum_{t=i+1}^{n}b_{2,t-i+2}e_t\Big)=0,
\end{align*}
because $\sum_{i=3}^{t-1}b_{2,i}b_{1,t-i+2}=\sum_{i=3}^{t-1}b_{1,i}b_{2,t-i+2}$. On the other hand,
\[
[e_1,e_2]\cdot e_2=-e_3\cdot e_2=-b_{2,2}e_3-\sum_{t=4}^{n}b_{2,t-1}e_t.
\]
Hence we obtain
\[
b_{2,t}=0,\qquad 2\le t\le n-1.
\]
Consequently $e_i\cdot e_j=0$ for $2\le i,j\le n$, except $e_2\cdot e_2=b_{2,n}e_n$. Considering the
identity for $\{e_1,e_2,e_1\}$:
\[
[e_1,e_2]\cdot e_1=e_1\cdot(e_2\cdot e_1)-e_2\cdot(e_1\cdot e_1)=e_1\cdot\Big(\sum_{i=3}^{n}b_{1,i}e_i\Big)-e_2\cdot\Big(\sum_{i=4}^{n}a_{1,i}e_i\Big)=\sum_{t=4}^{n}\sum_{i=3}^{t-1}b_{1,i}b_{1,t-i+2}e_t.
\]
On the other hand,
\[
[e_1,e_2]\cdot e_1=-e_3\cdot e_1=-\sum_{t=4}^{n}b_{1,t-1}e_t.
\]
So we obtain
\[
b_{1,t-1}+\sum_{i=3}^{t-1}b_{1,i}b_{1,t-i+2}=0,\qquad 4\le t\le n.
\]
For $t=4$ this is $b_{1,3}+b_{1,3}^2=0$, so $b_{1,3}\in\{0,-1\}$; for $5\le t\le n$ it reads
$(1+2b_{1,3})b_{1,t-1}=-\sum_{i=4}^{t-2}b_{1,i}b_{1,t-i+2}$, and since $1+2b_{1,3}\ne0$, induction
gives
\[
b_{1,t}=0,\qquad 4\le t\le n-1.
\]
Using these relations we have $e_1\cdot e_2=b_{1,3}e_3+b_{1,n}e_n$, $e_1\cdot e_i=b_{1,3}e_{i+1}$ for
$3\le i\le n-1$,
\begin{gather*}
e_2\cdot x=b_{1,3}\Big(e_2+\sum_{j=4}^{n-1}\alpha_{j-1}e_j\Big)+b_{1,n}e_{n-1}+c_{2,n}e_n,\\
e_i\cdot x=b_{1,3}\Big(e_i+\sum_{j=i+2}^{n}\alpha_{j-i+1}e_j\Big)+\delta_{i,3}\,b_{1,n}e_n,\quad 3\le i\le n,
\end{gather*}
where $\delta_{i,3}$ is the Kronecker symbol. Considering the identity for $\{e_2,x,e_2\}$:
\[
[e_2,x]\cdot e_2=e_2\cdot(x\cdot e_2)-x\cdot(e_2\cdot e_2)=b_{1,3}b_{2,n}e_n-b_{2,n}b_{1,3}e_n=0,
\]
because $e_2\cdot e_2=b_{2,n}e_n$, $e_2\cdot e_j=0$ for $j\ge3$ and $x\cdot e_n=b_{1,3}e_n$. On the
other hand,
\[
[e_2,x]\cdot e_2=\Big(e_2+\sum_{t=4}^{n}\alpha_{t-1}e_t\Big)\cdot e_2=b_{2,n}e_n.
\]
So we obtain $b_{2,n}=0$. Considering the identity for $\{e_1,e_2,x\}$ we have, since
$e_1\cdot x\in\spn\{e_3,\dots,e_n\}$ and $e_2\cdot e_j=0$,
\begin{align*}
[e_1,e_2]\cdot x&=-e_3\cdot x=-b_{1,3}\Big(e_3+\sum_{j=5}^{n}\alpha_{j-2}e_j\Big)-b_{1,n}e_n,\\
e_1\cdot(e_2\cdot x)-e_2\cdot(e_1\cdot x)&=b_{1,3}^2\Big(e_3+\sum_{j=5}^{n}\alpha_{j-2}e_j\Big)+2b_{1,3}b_{1,n}e_n.
\end{align*}
Comparing, we get $b_{1,3}+b_{1,3}^2=0$ (known) and $(1+2b_{1,3})b_{1,n}=0$, that is, $b_{1,n}=0$.
Now $e_2\cdot x=b_{1,3}\Theta_\alpha(e_2)+(c_{2,n}-b_{1,3}\alpha_{n-1})e_n$ and
$e_i\cdot x=b_{1,3}\Theta_\alpha(e_i)$ for $i\ge3$, where $\Theta_\alpha(e_i)=[e_i,x]$. Considering
the identity for $\{e_2,x,x\}$ and writing $c=c_{2,n}-b_{1,3}\alpha_{n-1}$, we have
\begin{align*}
[e_2,x]\cdot x&=\Theta_\alpha(e_2)\cdot x=b_{1,3}\Theta_\alpha^2(e_2)+c\,e_n,\\
e_2\cdot(x\cdot x)-x\cdot(e_2\cdot x)&=0-b_{1,3}\big(b_{1,3}\Theta_\alpha^2(e_2)+c\,e_n\big)-c\,b_{1,3}e_n,
\end{align*}
because $x\cdot x\in V$ and $e_2\cdot V=0$. Hence $(1+2b_{1,3})c=0$, i.e.\
$c_{2,n}=b_{1,3}\alpha_{n-1}$, and $e_2\cdot x=b_{1,3}\Theta_\alpha(e_2)$.

Thus, putting $s=-b_{1,3}\in\{0,1\}$, we obtain the products stated in the theorem. The converse is
part of Corollary~\ref{cor:uniform} below.
\end{proof}

The structures of Theorems~\ref{thm:cpa-s2} and \ref{thm:cpa-s4} can be described uniformly. Recall
the shift $\sigma\colon V\to V$, $\sigma(e_i)=e_{i+1}$, and the invertible operator
$\Theta_\alpha=\id_V+\sum_{k=3}^{n-1}\alpha_k\sigma^{k-1}$ of Section~\ref{sec:prelim}; for
$\alpha=0$ we have $\sfour(0)=\stwo$ and $\Theta_0=\id_V$.

\begin{corollary}\label{cor:uniform}
Let $n\ge4$ and $\alpha\in\C^{n-3}$ \textup{(}so that $\alpha=0$ gives $\stwo$\textup{)}, and write
$\Theta=\Theta_\alpha$. For $s\in\{0,1\}$ and $u\in V$ let $\varphi_{s,u}\colon R\to R$ be the linear
map
\[
\varphi_{s,u}(x)=sx+u,\qquad\varphi_{s,u}(e_1)=se_1+\Theta^{-1}\sigma(u),\qquad\varphi_{s,u}(v)=-sv\quad(v\in V).
\]
Then $x\cdot_{s,u}y:=[\varphi_{s,u}(x),y]$ is a CPA structure on $\sfour(\alpha)$, and every CPA
structure on $\sfour(\alpha)$ is of this form for a unique pair $(s,u)$. Explicitly, the nonzero
products are
\[
x\cdot x=\Theta(u),\quad x\cdot e_1=\sigma(u),\quad e_1\cdot e_1=\Theta^{-1}\sigma^2(u),\quad x\cdot v=-s\Theta(v),\quad e_1\cdot v=-s\sigma(v)\quad(v\in V),
\]
and $v\cdot w=0$ for $v,w\in V$. The structure $x\cdot_{s,u}y$ is nilpotent \textup{(}all $L_y$ are
nilpotent\textup{)} if and only if $s=0$.
\end{corollary}

\begin{proof}
\emph{Existence.} Write $\varphi_{s,u}=s\psi+\mu$, where $\psi(x)=x$, $\psi(e_1)=e_1$,
$\psi(v)=-v$ is the map of Corollary~\ref{cor:av} for $\mathfrak{a}=\spn\{x,e_1\}$,
$\mathfrak{v}=V$, and $\mu(x)=u$, $\mu(e_1)=\Theta^{-1}\sigma(u)$, $\mu(V)=0$. We check the
hypotheses of Proposition~\ref{prop:phi}. The products listed above are obtained from
$[v,x]=\Theta(v)$, $[v,e_1]=\sigma(v)$, $[e_1,x]=0$ and the fact that $\Theta$ commutes with
$\sigma$; for instance
$e_1\cdot x=[\Theta^{-1}\sigma(u),x]=\sigma(u)=[u,e_1]=x\cdot e_1$ and
$v\cdot x=[-sv,x]=-s\Theta(v)=[sx,v]=x\cdot v$. The table is symmetric, so
$[\varphi(y),z]=[\varphi(z),y]$. For the second hypothesis, note that $[R,R]\subseteq V$,
$\mu(V)=0$ and $[\mu(y),\mu(z)]=0$, so that
\[
\varphi([y,z])-[\varphi(y),\varphi(z)]=s\big(\psi([y,z])-[\psi(y),\psi(z)]\big)-s\big([\psi(y),\mu(z)]+[\mu(y),\psi(z)]\big)
\]
(using $s^2=s$). The first bracket vanishes by the proof of Corollary~\ref{cor:av}. The second
vanishes on all pairs of basis vectors: it is antisymmetric in $(y,z)$, it vanishes if $y$ or $z$
lies in $V$ (since $\mu(V)=0$ and $[V,V]=0$), and for $(y,z)=(x,e_1)$ it equals
$[x,\Theta^{-1}\sigma(u)]+[u,e_1]=-\sigma(u)+\sigma(u)=0$. Hence Proposition~\ref{prop:phi} applies.

\emph{Every CPA structure is of this form.} By Theorems~\ref{thm:cpa-s2} (for $\alpha=0$) and
\ref{thm:cpa-s4} (for $\alpha\ne0$), every CPA structure satisfies, for some $s\in\{0,1\}$,
\[
e_1\cdot v=-s\sigma(v),\qquad x\cdot v=-s\Theta(v),\qquad v\cdot w=0\qquad(v,w\in V),
\]
and $e_1\cdot e_1$, $e_1\cdot x$, $x\cdot x\in V$ are given by the formulas of these theorems. Put
$u:=\Theta^{-1}(x\cdot x)\in V$. In the notation of Theorem~\ref{thm:cpa-s4} (with $\alpha_t=0$ if
$\alpha=0$, $a_{1,t}=\alpha_{1,t}$, $c_{1,n}=\delta_{1,n}$, $c_{x,n}=\delta_{x,n}$), let
$p=\sum_{j=3}^{n-1}a_{1,j+1}e_j$. Then $e_1\cdot e_1=\sigma(p)$, and the coefficients of
$e_3,\dots,e_{n-1}$ in $e_1\cdot x$ coincide with those of $\Theta(p)$, so that
$e_1\cdot x=\Theta(p)+c\,e_n$ for some $c\in\C$. Moreover, by Step~1 of the proofs of
Theorems~\ref{thm:cpa-s2} and \ref{thm:cpa-s4}, $x\cdot x=d_x(x)=\Theta(q)+c'e_n$ with
$q=\sum_{j=2}^{n-1}a_{x,j+1}e_j$ and $c'\in\C$, where $\sigma(q)=\sum_{t=3}^{n}a_{x,t}e_t=d_x(e_1)=e_1\cdot x$.
Since $\Theta(e_n)=e_n$, we get $u=q+c'e_n$, hence
\[
\sigma(u)=\sigma(q)=e_1\cdot x,\qquad\Theta^{-1}\sigma^2(u)=\Theta^{-1}\sigma\big(\Theta(p)+ce_n\big)=\sigma(p)=e_1\cdot e_1.
\]
Therefore all products coincide with those of $\cdot_{s,u}$. The pair $(s,u)$ is determined by the
structure, since $x\cdot v=-s\Theta(v)$ and $x\cdot x=\Theta(u)$.

\emph{Nilpotency.} If $s=0$, then every $L_y=\ad_{\mu(y)}$ with $\mu(y)\in V$ satisfies
$L_y(R)\subseteq V$ and $L_y(V)=0$, so $L_y^2=0$. If $s=1$, then $L_x|_V=-\Theta$ is invertible.
\end{proof}
\subsection{CPA structures on the solvable Lie algebras with nilradical \texorpdfstring{$\QQ$}{Q(2n)}}

\begin{theorem}\label{thm:cpa-r1}
Let $(\rr(\lambda),\cdot,[-,-])$ be a nontrivial CPA structure on the Lie algebra $\rr(\lambda)$,
$n\ge3$, $\lambda\in\C$.
\begin{enumerate}
\item[(a)] If $\lambda\ne0$, the multiplication of $(\rr(\lambda),\cdot)$ has the form $x\cdot x=e_{2n}$.
\item[(b)] If $\lambda=0$, the multiplication of $(\rr(0),\cdot)$ has the form
\[
x\cdot x=(2n-3)a\,e_{2n-1}+\theta e_{2n},\qquad x\cdot e_2=-a\,e_{2n},\qquad a,\theta\in\C.
\]
\end{enumerate}
Conversely, all these products are CPA structures.
\end{theorem}

\begin{proof}
For any $y\in\rr(\lambda)$ the operator $d_y$ is a derivation. Hence, from
Theorem~\ref{thm:der-r1}, for $y\in\{e_1,\dots,e_{2n},x\}$ we derive
\begin{align*}
d_y(e_1)&=\alpha_{y,1}e_1+\sum_{t=3}^{2n}\alpha_{y,t}e_t,\qquad d_y(e_2)=\beta_{y,2}e_2+\beta_{y,3}e_3+\beta_{y,2n}e_{2n},\\
d_y(e_j)&=\big((j-2)\alpha_{y,1}+\beta_{y,2}\big)e_j+\beta_{y,3}e_{j+1}+(-1)^{j-1}\alpha_{y,2n+2-j}e_{2n},\quad 3\le j\le 2n-2,\\
d_y(e_{2n-1})&=\big((2n-3)\alpha_{y,1}+\beta_{y,2}\big)e_{2n-1}+\alpha_{y,3}e_{2n},\qquad d_y(e_{2n})=\big((2n-3)\alpha_{y,1}+2\beta_{y,2}\big)e_{2n},\\
d_y(x)&=-\beta_{y,3}e_1+\sum_{j=2}^{2n-2}(j-2+\lambda)\alpha_{y,j+1}e_j+(3-2n-\lambda)\beta_{y,2n}e_{2n-1}+\delta_{y,2n}e_{2n},
\end{align*}
with the restrictions $(n-2+\lambda)\alpha_{y,2n}=0$. As before, $\alpha_{i,t}$ stands for
$\alpha_{e_i,t}$, etc.

\emph{Step 1.} Now considering the property $d_{e_1}(e_2)=e_1\cdot e_2=e_2\cdot e_1=d_{e_2}(e_1)$:
\[
\beta_{1,2}e_2+\beta_{1,3}e_3+\beta_{1,2n}e_{2n}=\alpha_{2,1}e_1+\sum_{t=3}^{2n}\alpha_{2,t}e_t.
\]
Comparing the coefficients of the basis elements we obtain
\[
\alpha_{2,1}=0,\quad\beta_{1,2}=0,\quad\alpha_{2,3}=\beta_{1,3},\quad\alpha_{2,t}=0\ (4\le t\le 2n-1),\quad\alpha_{2,2n}=\beta_{1,2n}.
\]
Now considering the property $d_{e_1}(e_i)=d_{e_i}(e_1)$ for $3\le i\le 2n-2$:
\[
\alpha_{i,1}e_1+\sum_{t=3}^{2n}\alpha_{i,t}e_t=(i-2)\alpha_{1,1}e_i+\beta_{1,3}e_{i+1}+(-1)^{i-1}\alpha_{1,2n+2-i}e_{2n},
\]
we obtain
\[
\alpha_{i,1}=0,\quad\alpha_{i,i}=(i-2)\alpha_{1,1},\quad\alpha_{i,i+1}=\beta_{1,3},\quad\alpha_{i,2n}=(-1)^{i-1}\alpha_{1,2n+2-i},\quad\alpha_{i,t}=0\ \text{otherwise}.
\]
For $i=2n-1$ the property $d_{e_1}(e_{2n-1})=d_{e_{2n-1}}(e_1)$ reads
$\alpha_{2n-1,1}e_1+\sum_{t=3}^{2n}\alpha_{2n-1,t}e_t=(2n-3)\alpha_{1,1}e_{2n-1}+\alpha_{1,3}e_{2n}$, so
that
\[
\alpha_{2n-1,1}=0,\qquad\alpha_{2n-1,2n-1}=(2n-3)\alpha_{1,1},\qquad\alpha_{2n-1,2n}=\alpha_{1,3},\qquad\alpha_{2n-1,t}=0\ \text{otherwise},
\]
and for $i=2n$ the property $d_{e_1}(e_{2n})=d_{e_{2n}}(e_1)$ gives $\alpha_{2n,1}=0$,
$\alpha_{2n,t}=0$ ($3\le t\le 2n-1$), $\alpha_{2n,2n}=(2n-3)\alpha_{1,1}$. The restrictions
$(n-2+\lambda)\alpha_{i,2n}=0$, $2\le i\le 2n-1$, give
\[
(n-2+\lambda)\alpha_{1,t}=0\ (3\le t\le 2n-1),\qquad(n-2+\lambda)\beta_{1,2n}=0.
\]
Now considering the property $d_{e_2}(e_i)=d_{e_i}(e_2)$ for $3\le i\le 2n-2$ (note that
$\alpha_{2,2n+2-i}=0$ since $4\le 2n+2-i\le 2n-1$):
\[
\beta_{2,2}e_i+\beta_{2,3}e_{i+1}=\beta_{i,2}e_2+\beta_{i,3}e_3+\beta_{i,2n}e_{2n}.
\]
For $i=3$ we obtain $\beta_{3,2}=0$, $\beta_{3,3}=\beta_{2,2}$, $\beta_{2,3}=0$, $\beta_{3,2n}=0$, and
for $i=4$ we obtain $\beta_{2,2}=0$. Hence
\[
\beta_{2,2}=\beta_{2,3}=0,\qquad\beta_{i,2}=\beta_{i,3}=\beta_{i,2n}=0,\quad 3\le i\le 2n-2.
\]
The property $d_{e_2}(e_{2n-1})=d_{e_{2n-1}}(e_2)$ reads
$\beta_{1,3}e_{2n}=\beta_{2n-1,2}e_2+\beta_{2n-1,3}e_3+\beta_{2n-1,2n}e_{2n}$, so
$\beta_{2n-1,2}=\beta_{2n-1,3}=0$ and $\beta_{2n-1,2n}=\beta_{1,3}$; the property
$d_{e_2}(e_{2n})=d_{e_{2n}}(e_2)$ gives $\beta_{2n,2}=\beta_{2n,3}=\beta_{2n,2n}=0$.

Next we consider the property $d_{e_i}(e_j)=d_{e_j}(e_i)$ for $3\le i<j\le 2n-1$. By the relations
obtained so far, $d_{e_i}(e_j)=(-1)^{j-1}\alpha_{i,2n+2-j}e_{2n}$. For $(i,j)=(3,2n-2)$ we get
$-\alpha_{3,4}e_{2n}=\alpha_{2n-2,2n-1}e_{2n}$, i.e.\ $-\beta_{1,3}=\beta_{1,3}$, and for
$(i,j)=(3,2n-1)$ we get $\alpha_{3,3}e_{2n}=\alpha_{2n-1,2n-1}e_{2n}$, i.e.\
$\alpha_{1,1}=(2n-3)\alpha_{1,1}$. Hence
\[
\beta_{1,3}=0,\qquad\alpha_{1,1}=0,
\]
and then $d_{e_i}(e_j)=0$ for all $3\le i,j\le 2n$.

Now considering the property $d_{e_1}(x)=e_1\cdot x=x\cdot e_1=d_x(e_1)$:
\[
\sum_{t=2}^{2n-2}(t-2+\lambda)\alpha_{1,t+1}e_t+(3-2n-\lambda)\beta_{1,2n}e_{2n-1}+\delta_{1,2n}e_{2n}=\alpha_{x,1}e_1+\sum_{t=3}^{2n}\alpha_{x,t}e_t.
\]
Comparing the coefficients of the basis elements we obtain
\begin{gather*}
\alpha_{x,1}=0,\qquad\lambda\alpha_{1,3}=0,\qquad\alpha_{x,t}=(t-2+\lambda)\alpha_{1,t+1}\ (3\le t\le 2n-2),\\
\alpha_{x,2n-1}=(3-2n-\lambda)\beta_{1,2n},\qquad\alpha_{x,2n}=\delta_{1,2n}.
\end{gather*}
The restriction $(n-2+\lambda)\alpha_{x,2n}=0$ gives $(n-2+\lambda)\delta_{1,2n}=0$. Now considering
the property $d_{e_2}(x)=e_2\cdot x=x\cdot e_2=d_x(e_2)$:
\[
(3-2n-\lambda)\beta_{2,2n}e_{2n-1}+\delta_{2,2n}e_{2n}=\beta_{x,2}e_2+\beta_{x,3}e_3+\beta_{x,2n}e_{2n},
\]
we obtain
\[
\beta_{x,2}=\beta_{x,3}=0,\qquad(3-2n-\lambda)\beta_{2,2n}=0,\qquad\beta_{x,2n}=\delta_{2,2n}.
\]
From the property $d_{e_i}(x)=d_x(e_i)$ for $3\le i\le 2n-1$ we have
$\delta_{i,2n}e_{2n}=(-1)^{i-1}\alpha_{x,2n+2-i}e_{2n}$, i.e.\
$\delta_{i,2n}=(-1)^{i-1}\alpha_{x,2n+2-i}$, and from $d_{e_{2n}}(x)=d_x(e_{2n})$ we have
$\delta_{2n,2n}=0$.

Thus, we obtain
\begin{gather*}
e_1\cdot e_1=\sum_{t=3}^{2n}\alpha_{1,t}e_t,\qquad e_1\cdot e_2=\beta_{1,2n}e_{2n},\qquad e_1\cdot e_i=(-1)^{i-1}\alpha_{1,2n+2-i}e_{2n}\quad(3\le i\le 2n-1),\\
e_2\cdot e_2=\beta_{2,2n}e_{2n},\qquad e_2\cdot x=\delta_{2,2n}e_{2n},\qquad e_i\cdot x=(-1)^{i-1}\alpha_{x,2n+2-i}e_{2n}\quad(3\le i\le 2n-1),\\
e_1\cdot x=\sum_{t=2}^{2n-2}(t-2+\lambda)\alpha_{1,t+1}e_t+(3-2n-\lambda)\beta_{1,2n}e_{2n-1}+\delta_{1,2n}e_{2n},\\
x\cdot x=\sum_{t=2}^{2n-3}(t-2+\lambda)(t-1+\lambda)\alpha_{1,t+2}e_t+(2n-4+\lambda)(3-2n-\lambda)\beta_{1,2n}e_{2n-2}\\
+(3-2n-\lambda)\delta_{2,2n}e_{2n-1}+\delta_{x,2n}e_{2n},
\end{gather*}
with the restrictions
\begin{gather*}
\lambda\alpha_{1,3}=0,\qquad(n-2+\lambda)\alpha_{1,t}=0\ (3\le t\le 2n),\\
(n-2+\lambda)\beta_{1,2n}=(n-2+\lambda)\delta_{1,2n}=0,\qquad(3-2n-\lambda)\beta_{2,2n}=0.
\end{gather*}
All other products are equal to zero.

\emph{Step 2.} Now we write the identity \eqref{eq:post} for the triple $\{e_1,x,e_1\}$. Since
$[e_1,x]=e_1$,
\[
e_1\cdot e_1=[e_1,x]\cdot e_1=e_1\cdot(x\cdot e_1)-x\cdot(e_1\cdot e_1).
\]
Here $x\cdot e_1\in\spn\{e_2,\dots,e_{2n}\}$ and $e_1\cdot e_t\in\C e_{2n}$ for $t\ge2$, so
$e_1\cdot(x\cdot e_1)\in\C e_{2n}$; similarly $x\cdot(e_1\cdot e_1)=\sum_t\alpha_{1,t}\,x\cdot e_t\in\C e_{2n}$.
Hence $\alpha_{1,t}=0$ for $3\le t\le 2n-1$. Then $e_1\cdot e_i=0$ for $3\le i\le 2n-1$,
$x\cdot e_1=(3-2n-\lambda)\beta_{1,2n}e_{2n-1}+\delta_{1,2n}e_{2n}$, and the same identity gives
\[
\alpha_{1,2n}e_{2n}=e_1\cdot\big((3-2n-\lambda)\beta_{1,2n}e_{2n-1}+\delta_{1,2n}e_{2n}\big)-\alpha_{1,2n}\,x\cdot e_{2n}=0,
\]
so $\alpha_{1,2n}=0$. Next, for the triple $\{e_1,x,x\}$ we have
\[
e_1\cdot x=[e_1,x]\cdot x=e_1\cdot(x\cdot x)-x\cdot(e_1\cdot x).
\]
Now $x\cdot x\in\spn\{e_{2n-2},e_{2n-1},e_{2n}\}$, so $e_1\cdot(x\cdot x)=0$; and
$x\cdot(e_1\cdot x)=(3-2n-\lambda)\beta_{1,2n}\,x\cdot e_{2n-1}=(3-2n-\lambda)\beta_{1,2n}\alpha_{x,3}e_{2n}=0$,
since $\alpha_{x,3}=(1+\lambda)\alpha_{1,4}=0$. Hence $e_1\cdot x=0$, i.e.\
\[
(3-2n-\lambda)\beta_{1,2n}=0,\qquad\delta_{1,2n}=0.
\]
Since $3-2n-\lambda$ and $n-2+\lambda$ cannot vanish simultaneously (their sum is $1-n\ne0$), we get
$\beta_{1,2n}=0$. Thus $d_{e_1}=0$, $e_i\cdot x=0$ for $3\le i\le 2n$, and
\[
e_2\cdot e_2=\beta_{2,2n}e_{2n},\qquad e_2\cdot x=\delta_{2,2n}e_{2n},\qquad x\cdot x=(3-2n-\lambda)\delta_{2,2n}e_{2n-1}+\delta_{x,2n}e_{2n}.
\]
Now we write the identity \eqref{eq:post} for the triples $\{e_2,x,e_2\}$ and $\{e_2,x,x\}$. Since
$[e_2,x]=\lambda e_2$ and $e_2\cdot e_{2n-1}=e_2\cdot e_{2n}=x\cdot e_{2n}=0$,
\begin{align*}
\lambda\,e_2\cdot e_2&=[e_2,x]\cdot e_2=e_2\cdot(x\cdot e_2)-x\cdot(e_2\cdot e_2)=\delta_{2,2n}\,e_2\cdot e_{2n}-\beta_{2,2n}\,x\cdot e_{2n}=0,\\
\lambda\,e_2\cdot x&=[e_2,x]\cdot x=e_2\cdot(x\cdot x)-x\cdot(e_2\cdot x)=(3-2n-\lambda)\delta_{2,2n}\,e_2\cdot e_{2n-1}-\delta_{2,2n}\,x\cdot e_{2n}=0.
\end{align*}
Hence $\lambda\beta_{2,2n}=0$ and $\lambda\delta_{2,2n}=0$. Together with
$(3-2n-\lambda)\beta_{2,2n}=0$ this gives $\beta_{2,2n}=0$ (because $\lambda$ and $3-2n-\lambda$ are
not both zero).

If $\lambda\ne0$, then $\delta_{2,2n}=0$ and we obtain $x\cdot x=\theta e_{2n}$ with
$\theta=\delta_{x,2n}\ne0$. In the basis $e_1'=e_1$, $e_i'=te_i$ ($2\le i\le 2n-1$),
$e_{2n}'=t^2e_{2n}$, $x'=x$ with $t^2=\theta$, which is the image of the standard basis under an
automorphism (Lemma~\ref{lem:aut}(iii)), we get $x'\cdot x'=\theta e_{2n}=e'_{2n}$; this is (a).
If $\lambda=0$, we put $a=-\delta_{2,2n}$ and $\theta=\delta_{x,2n}$ and obtain
$x\cdot x=(2n-3)a\,e_{2n-1}+\theta e_{2n}$ and $x\cdot e_2=-a\,e_{2n}$, which is (b).

Conversely, case (a) is a CPA structure by Lemma~\ref{lem:top}. In case (b) we have
$d_x=a\ad_{e_{2n-1}}+\theta X$ and $d_{e_2}=-aX$, where $X$ is the derivation $x\mapsto e_{2n}$,
$N\mapsto0$, and $\ad_{e_{2n-1}}$ maps $e_2\mapsto-e_{2n}$, $x\mapsto(2n-3)e_{2n-1}$ (since
$\lambda=0$) and the other basis vectors to $0$; all other $d_{e_k}$ vanish. Thus all $d_y$ are
derivations and the product is commutative. In \eqref{eq:post} the left hand side vanishes, because
$[R,R]=\spn\{e_1,e_3,e_4,\dots,e_{2n}\}$ for $\lambda=0$ and $d_{e_k}=0$ for $k\ne2$; the right hand
side vanishes, because all products lie in $\spn\{e_{2n-1},e_{2n}\}$ and
$d_y(e_{2n-1})=d_y(e_{2n})=0$ for all $y$.
\end{proof}

\begin{theorem}\label{thm:cpa-r2}
Let $(\rr(2-n,\varepsilon),\cdot,[-,-])$ be a nontrivial CPA structure on the Lie algebra
$\rr(2-n,\varepsilon)$, $n\ge3$, $\varepsilon=\pm1$. Then the multiplication of
$(\rr(2-n,\varepsilon),\cdot)$ has the form
\[
x\cdot x=e_{2n}
\]
with all other products of basis elements being zero.
\end{theorem}

\begin{proof}
By Theorem~\ref{thm:der-r2}, for $y\in\{e_1,\dots,e_{2n},x\}$ we derive
\begin{align*}
d_y(e_1)&=\alpha_{y,1}e_1+\sum_{t=3}^{2n}\alpha_{y,t}e_t,\qquad d_y(e_2)=(2-n)\alpha_{y,1}e_2+\beta_{y,3}e_3+\beta_{y,2n}e_{2n},\\
d_y(e_j)&=(j-n)\alpha_{y,1}e_j+\beta_{y,3}e_{j+1}+(-1)^{j-1}\alpha_{y,2n+2-j}e_{2n},\quad 3\le j\le 2n-2,\\
d_y(e_{2n-1})&=(n-1)\alpha_{y,1}e_{2n-1}+\alpha_{y,3}e_{2n},\qquad d_y(e_{2n})=\alpha_{y,1}e_{2n},\\
d_y(x)&=-\beta_{y,3}e_1+\sum_{t=2}^{2n-2}(t-n)\alpha_{y,t+1}e_t+(1-n)\beta_{y,2n}e_{2n-1}+\delta_{y,2n}e_{2n}.
\end{align*}

\emph{Step 1.} Now considering the property $d_{e_1}(e_2)=d_{e_2}(e_1)$:
\[
(2-n)\alpha_{1,1}e_2+\beta_{1,3}e_3+\beta_{1,2n}e_{2n}=\alpha_{2,1}e_1+\sum_{t=3}^{2n}\alpha_{2,t}e_t.
\]
Comparing the coefficients of the basis elements we obtain
\[
\alpha_{1,1}=\alpha_{2,1}=0,\qquad\alpha_{2,t}=0\ (4\le t\le 2n-1),\qquad\alpha_{2,3}=\beta_{1,3},\qquad\alpha_{2,2n}=\beta_{1,2n}.
\]
Now considering the property $d_{e_1}(e_i)=d_{e_i}(e_1)$ for $3\le i\le 2n-2$:
\[
\alpha_{i,1}e_1+\sum_{t=3}^{2n}\alpha_{i,t}e_t=\beta_{1,3}e_{i+1}+(-1)^{i-1}\alpha_{1,2n+2-i}e_{2n},
\]
we obtain
\[
\alpha_{i,1}=0,\qquad\alpha_{i,i+1}=\beta_{1,3},\qquad\alpha_{i,2n}=(-1)^{i-1}\alpha_{1,2n+2-i},\qquad\alpha_{i,t}=0\ \text{otherwise}.
\]
The property $d_{e_1}(e_{2n-1})=d_{e_{2n-1}}(e_1)$ reads
$\alpha_{2n-1,1}e_1+\sum_{t=3}^{2n}\alpha_{2n-1,t}e_t=\alpha_{1,3}e_{2n}$, so
\[
\alpha_{2n-1,1}=0,\qquad\alpha_{2n-1,2n}=\alpha_{1,3},\qquad\alpha_{2n-1,t}=0\quad(3\le t\le 2n-1),
\]
and the property $d_{e_1}(e_{2n})=d_{e_{2n}}(e_1)$ gives $\alpha_{2n,1}=0$ and $\alpha_{2n,t}=0$
($3\le t\le 2n$).

Now considering the property $d_{e_2}(e_i)=d_{e_i}(e_2)$ for $3\le i\le 2n-2$ (here
$\alpha_{2,2n+2-i}=0$):
\[
\beta_{i,3}e_3+\beta_{i,2n}e_{2n}=\beta_{2,3}e_{i+1},
\]
we obtain $\beta_{2,3}=0$ and $\beta_{i,3}=\beta_{i,2n}=0$ for $3\le i\le 2n-2$. The property
$d_{e_2}(e_{2n-1})=d_{e_{2n-1}}(e_2)$ reads
$\alpha_{2,3}e_{2n}=\beta_{2n-1,3}e_3+\beta_{2n-1,2n}e_{2n}$, so $\beta_{2n-1,3}=0$ and
$\beta_{2n-1,2n}=\alpha_{2,3}=\beta_{1,3}$. The property $d_{e_2}(e_{2n})=d_{e_{2n}}(e_2)$ gives
$\beta_{2n,3}=\beta_{2n,2n}=0$. Next, for $3\le i<j\le 2n-1$ we have
$d_{e_i}(e_j)=(-1)^{j-1}\alpha_{i,2n+2-j}e_{2n}$; for $(i,j)=(3,2n-2)$ the property
$d_{e_i}(e_j)=d_{e_j}(e_i)$ gives $-\alpha_{3,4}=\alpha_{2n-2,2n-1}$, that is, $\beta_{1,3}=0$.
Consequently $d_{e_i}(e_j)=0$ for $2\le i,j\le 2n$, $(i,j)\ne(2,2)$, and
$d_{e_2}(e_2)=\beta_{2,2n}e_{2n}$.

Now considering the property $d_{e_1}(x)=d_x(e_1)$:
\[
\sum_{t=2}^{2n-2}(t-n)\alpha_{1,t+1}e_t+(1-n)\beta_{1,2n}e_{2n-1}+\delta_{1,2n}e_{2n}=\alpha_{x,1}e_1+\sum_{t=3}^{2n}\alpha_{x,t}e_t,
\]
we obtain
\[
\alpha_{x,1}=0,\quad\alpha_{1,3}=0,\quad\alpha_{x,t}=(t-n)\alpha_{1,t+1}\ (3\le t\le 2n-2),\quad\alpha_{x,2n-1}=(1-n)\beta_{1,2n},\quad\alpha_{x,2n}=\delta_{1,2n}.
\]
Now considering the property $d_{e_2}(x)=d_x(e_2)$:
\[
(1-n)\beta_{2,2n}e_{2n-1}+\delta_{2,2n}e_{2n}=\beta_{x,3}e_3+\beta_{x,2n}e_{2n},
\]
we obtain $\beta_{x,3}=0$, $\beta_{2,2n}=0$ and $\beta_{x,2n}=\delta_{2,2n}$. From the property
$d_{e_i}(x)=d_x(e_i)$ for $3\le i\le 2n-1$ we have $\delta_{i,2n}=(-1)^{i-1}\alpha_{x,2n+2-i}$, and
from $d_{e_{2n}}(x)=d_x(e_{2n})$ we have $\delta_{2n,2n}=0$.

Thus, we obtain
\begin{gather*}
e_1\cdot e_1=\sum_{t=4}^{2n}\alpha_{1,t}e_t,\qquad e_1\cdot e_2=\beta_{1,2n}e_{2n},\qquad e_1\cdot e_i=(-1)^{i-1}\alpha_{1,2n+2-i}e_{2n}\quad(3\le i\le 2n-2),\\
e_1\cdot x=\sum_{t=3}^{2n-2}(t-n)\alpha_{1,t+1}e_t+(1-n)\beta_{1,2n}e_{2n-1}+\delta_{1,2n}e_{2n},\qquad e_2\cdot x=\delta_{2,2n}e_{2n},\\
e_i\cdot x=(-1)^{i-1}\alpha_{x,2n+2-i}e_{2n}\quad(3\le i\le 2n-1),\\
x\cdot x=\sum_{t=2}^{2n-3}(t-n)(t+1-n)\alpha_{1,t+2}e_t+(n-2)(1-n)\beta_{1,2n}e_{2n-2}+(1-n)\delta_{2,2n}e_{2n-1}+\delta_{x,2n}e_{2n},
\end{gather*}
and all other products are zero.

\emph{Step 2.} Considering the identity \eqref{eq:post} for $\{e_1,x,e_1\}$: since
$[e_1,x]=e_1+\varepsilon e_{2n}$ and $e_{2n}\cdot e_1=0$,
\[
e_1\cdot e_1=[e_1,x]\cdot e_1=e_1\cdot(x\cdot e_1)-x\cdot(e_1\cdot e_1).
\]
As in the proof of Theorem~\ref{thm:cpa-r1}, the right hand side lies in $\C e_{2n}$, so
$\alpha_{1,t}=0$ for $4\le t\le 2n-1$; then $e_1\cdot e_i=0$ for $3\le i\le 2n-2$ and the right hand
side equals $e_1\cdot((1-n)\beta_{1,2n}e_{2n-1}+\delta_{1,2n}e_{2n})-\alpha_{1,2n}\,x\cdot e_{2n}=0$,
so $\alpha_{1,2n}=0$. Considering the identity for $\{e_1,x,x\}$: since $e_{2n}\cdot x=0$,
\[
e_1\cdot x=[e_1,x]\cdot x=e_1\cdot(x\cdot x)-x\cdot(e_1\cdot x)=0-(1-n)\beta_{1,2n}\alpha_{x,3}e_{2n}=0,
\]
because $e_1\cdot e_i=0$ for $i\ge3$ and $\alpha_{x,3}=(3-n)\alpha_{1,4}=0$. Hence $\beta_{1,2n}=0$
and $\delta_{1,2n}=0$. Considering the identity for $\{e_2,x,x\}$: since $[e_2,x]=(2-n)e_2$ and
$e_2\cdot e_{2n-1}=e_2\cdot e_{2n}=x\cdot e_{2n}=0$,
\[
(2-n)\delta_{2,2n}e_{2n}=[e_2,x]\cdot x=e_2\cdot(x\cdot x)-x\cdot(e_2\cdot x)=0,
\]
so $\delta_{2,2n}=0$. Thus we obtain $x\cdot x=\delta_{x,2n}e_{2n}$. Finally, the map
$e_1\mapsto\delta_{x,2n}e_1$, $e_i\mapsto\delta_{x,2n}^{i-n}e_i$ ($2\le i\le 2n-1$),
$e_{2n}\mapsto\delta_{x,2n}e_{2n}$, $x\mapsto x$ is an automorphism of $\rr(2-n,\varepsilon)$
(Lemma~\ref{lem:aut}(iv)). In the new basis $x'\cdot x'=\delta_{x,2n}e_{2n}=e'_{2n}$.
\end{proof}

\begin{theorem}\label{thm:cpa-r3}
Let $(\rr(\lambda_5,\dots,\lambda_{2n-1}),\cdot,[-,-])$ be a nontrivial CPA structure on the Lie
algebra $\rr(\lambda_5,\dots,\lambda_{2n-1})$, $n\ge3$. Then the multiplication of
$(\rr(\lambda_5,\dots,\lambda_{2n-1}),\cdot)$ has the form
\[
x\cdot x=e_{2n},
\]
with all other products of basis elements being zero.
\end{theorem}

\begin{proof}
By Theorem~\ref{thm:der-r3}, for $y\in\{e_1,\dots,e_{2n},x\}$ we derive
\begin{align*}
d_y(e_1)&=\alpha_{y,1}e_1+\sum_{t=3}^{2n-1}\alpha_{y,t}e_t,\qquad d_y(e_2)=\beta_{y,2}e_2+\sum_{k=1}^{n-1}\beta_{y,2k+1}e_{2k+1}+\beta_{y,2n}e_{2n},\\
d_y(e_j)&=\big((j-2)\alpha_{y,1}+\beta_{y,2}\big)e_j+\sum_{k=1}^{\lfloor(2n-j)/2\rfloor}\beta_{y,2k+1}e_{j+2k-1}\\
&\quad+(-1)^{j-1}\alpha_{y,2n+2-j}e_{2n},\qquad 3\le j\le 2n-1,\\
d_y(e_{2n})&=\big((2n-3)\alpha_{y,1}+2\beta_{y,2}\big)e_{2n},\\
d_y(x)&=\sum_{j=2}^{2n-2}\Big(\alpha_{y,j+1}+\sum_{k=2}^{\lfloor j/2\rfloor}\lambda_{2k+1}\alpha_{y,j+2-2k}\Big)e_j\\
&\quad+\Big(\sum_{k=2}^{n-1}\lambda_{2k+1}\alpha_{y,2n+1-2k}-\beta_{y,2n}\Big)e_{2n-1}+\delta_{y,2n}e_{2n},
\end{align*}
where $\alpha_{y,1}=0$ if $\lambda\ne0$.

\emph{Step 1.} Considering the property $d_{e_1}(e_2)=d_{e_2}(e_1)$:
\[
\beta_{1,2}e_2+\sum_{k=1}^{n-1}\beta_{1,2k+1}e_{2k+1}+\beta_{1,2n}e_{2n}=\alpha_{2,1}e_1+\sum_{t=3}^{2n-1}\alpha_{2,t}e_t,
\]
we obtain
\[
\beta_{1,2}=\beta_{1,2n}=0,\qquad\alpha_{2,1}=0,\qquad\alpha_{2,2k+1}=\beta_{1,2k+1}\ (1\le k\le n-1),\qquad\alpha_{2,2k}=0\ (2\le k\le n-1).
\]
Considering the property $d_{e_1}(e_i)=d_{e_i}(e_1)$ for $3\le i\le 2n-1$:
\[
\alpha_{i,1}e_1+\sum_{t=3}^{2n-1}\alpha_{i,t}e_t=(i-2)\alpha_{1,1}e_i+\sum_k\beta_{1,2k+1}e_{i+2k-1}+(-1)^{i-1}\alpha_{1,2n+2-i}e_{2n},
\]
we obtain, comparing the coefficients of $e_{2n}$, that $\alpha_{1,t}=0$ for $3\le t\le 2n-1$, and
moreover
\[
\alpha_{i,1}=0,\qquad\alpha_{i,i}=(i-2)\alpha_{1,1},\qquad\alpha_{i,i+2k-1}=\beta_{1,2k+1},\qquad\alpha_{i,t}=0\ \text{otherwise}.
\]
The property $d_{e_1}(e_{2n})=d_{e_{2n}}(e_1)$ reads
$(2n-3)\alpha_{1,1}e_{2n}=\alpha_{2n,1}e_1+\sum_{t=3}^{2n-1}\alpha_{2n,t}e_t$, so $\alpha_{1,1}=0$ and
$\alpha_{2n,t}=0$ for all $t$. Hence $d_{e_1}(e_1)=0$ and $\alpha_{i,i}=0$.

Considering the property $d_{e_2}(e_i)=d_{e_i}(e_2)$ for $3\le i\le 2n-1$:
\[
\beta_{2,2}e_i+\sum_k\beta_{2,2k+1}e_{i+2k-1}+(-1)^{i-1}\alpha_{2,2n+2-i}e_{2n}=\beta_{i,2}e_2+\sum_k\beta_{i,2k+1}e_{2k+1}+\beta_{i,2n}e_{2n}.
\]
For $i=3$ the left hand side contains $\beta_{2,2}e_3$ and the terms $\beta_{2,2k+1}e_{2k+2}$ with even
indices $2k+2\le 2n-1$, while the right hand side contains only $e_2$ and odd indices; hence
$\beta_{3,2}=0$, $\beta_{3,3}=\beta_{2,2}$, $\beta_{3,2k+1}=0$ ($k\ge2$) and $\beta_{2,2k+1}=0$ for
$1\le k\le n-2$, together with $\beta_{3,2n}=\alpha_{2,2n-1}=\beta_{1,2n-1}$. For $i=4$ the left hand
side contains $\beta_{2,2}e_4$ with an even index, so $\beta_{2,2}=0$. Consequently, for
$3\le i\le 2n-1$, $d_{e_2}(e_i)=(-1)^{i-1}\alpha_{2,2n+2-i}e_{2n}$ and
\[
\beta_{i,2}=0,\qquad\beta_{i,2k+1}=0\ (1\le k\le n-1),\qquad\beta_{i,2n}=(-1)^{i-1}\alpha_{2,2n+2-i},\qquad 3\le i\le 2n-1.
\]
The property $d_{e_2}(e_{2n})=d_{e_{2n}}(e_2)$ gives $\beta_{2n,2}=\beta_{2n,2k+1}=\beta_{2n,2n}=0$.

Next, for $3\le i<j\le 2n-1$ we have $d_{e_i}(e_j)=(-1)^{j-1}\alpha_{i,2n+2-j}e_{2n}$, and
$\alpha_{i,2n+2-j}=\beta_{1,2k+1}$ if $2n+2-j=i+2k-1$, i.e.\ if $i+j=2n+3-2k$, and $0$ otherwise. If
$i+j$ is odd and $7\le i+j\le 2n+1$, the property $d_{e_i}(e_j)=d_{e_j}(e_i)$ gives
$(-1)^{j-1}\beta_{1,2n+4-i-j}=(-1)^{i-1}\beta_{1,2n+4-i-j}$, and since $i,j$ have different parity,
$\beta_{1,2n+4-i-j}=0$. Taking $(i,j)=(3,j)$ with $j=4,6,\dots,2n-2$ we get
\[
\beta_{1,2k+1}=0,\qquad 1\le k\le n-2.
\]
Hence $d_{e_1}(e_2)=\beta_{1,2n-1}e_{2n-1}$, $d_{e_1}(e_i)=0$ for $i\ge3$,
$\alpha_{2,t}=\delta_{t,2n-1}\beta_{1,2n-1}$, $\alpha_{i,t}=0$ for $i\ge3$, and
$\beta_{i,2n}=\delta_{i,3}\beta_{1,2n-1}$ for $3\le i\le 2n-1$.

Considering the property $d_{e_1}(x)=d_x(e_1)$: since $\alpha_{1,t}=0$ and $\beta_{1,2n}=0$, we have
\[
\delta_{1,2n}e_{2n}=\alpha_{x,1}e_1+\sum_{t=3}^{2n-1}\alpha_{x,t}e_t,
\]
so $\alpha_{x,1}=0$, $\alpha_{x,t}=0$ for $3\le t\le 2n-1$ and $\delta_{1,2n}=0$. Considering the
property $d_{e_2}(x)=d_x(e_2)$: since $\alpha_{2,t}=\delta_{t,2n-1}\beta_{1,2n-1}$, the coefficient
of $e_{2n-2}$ in $d_{e_2}(x)$ is $\alpha_{2,2n-1}=\beta_{1,2n-1}$, and we get
\[
\beta_{1,2n-1}e_{2n-2}-\beta_{2,2n}e_{2n-1}+\delta_{2,2n}e_{2n}=\beta_{x,2}e_2+\sum_{k=1}^{n-1}\beta_{x,2k+1}e_{2k+1}+\beta_{x,2n}e_{2n}.
\]
Since $2n-2$ is even and $2n-2\ge4$, we obtain
\[
\beta_{1,2n-1}=0,\qquad\beta_{x,2}=0,\qquad\beta_{x,2k+1}=0\ (1\le k\le n-2),\qquad\beta_{x,2n-1}=-\beta_{2,2n},\qquad\beta_{x,2n}=\delta_{2,2n}.
\]
Therefore $d_{e_1}=0$, and $d_{e_i}(e_j)=0$ for all $i,j$ except
$d_{e_2}(e_2)=\beta_{2,2n-1}e_{2n-1}+\beta_{2,2n}e_{2n}$. From the property
$d_{e_i}(x)=d_x(e_i)$ for $3\le i\le 2n-1$ we get
$\delta_{i,2n}e_{2n}=\beta_{x,2n-1}e_{i+2n-3}+(-1)^{i-1}\alpha_{x,2n+2-i}e_{2n}=0$ (the first term is
absent since $i+2n-3>2n-1$), so $\delta_{i,2n}=0$; and from $d_{e_{2n}}(x)=d_x(e_{2n})$ we get
$\delta_{2n,2n}=0$. Thus, we obtain
\[
e_2\cdot e_2=\beta_{2,2n-1}e_{2n-1}+\beta_{2,2n}e_{2n},\qquad e_2\cdot x=-\beta_{2,2n}e_{2n-1}+\delta_{2,2n}e_{2n},\qquad x\cdot x=-\delta_{2,2n}e_{2n-1}+\delta_{x,2n}e_{2n},
\]
and all other products are zero.

\emph{Step 2.} Considering the identity \eqref{eq:post} for $\{e_2,x,e_2\}$: since
$[e_2,x]=e_2+\sum_{k=2}^{n-1}\lambda_{2k+1}e_{2k+1}$ and $e_{2k+1}\cdot e_2=0$ for $k\ge1$,
\begin{align*}
e_2\cdot e_2&=[e_2,x]\cdot e_2=e_2\cdot(x\cdot e_2)-x\cdot(e_2\cdot e_2)\\
&=e_2\cdot(-\beta_{2,2n}e_{2n-1}+\delta_{2,2n}e_{2n})-x\cdot(\beta_{2,2n-1}e_{2n-1}+\beta_{2,2n}e_{2n})=0.
\end{align*}
Hence $\beta_{2,2n-1}=\beta_{2,2n}=0$. Considering the identity for $\{e_2,x,x\}$: since
$e_{2k+1}\cdot x=0$ for $k\ge1$,
\[
e_2\cdot x=[e_2,x]\cdot x=e_2\cdot(x\cdot x)-x\cdot(e_2\cdot x)=e_2\cdot(-\delta_{2,2n}e_{2n-1}+\delta_{x,2n}e_{2n})-\delta_{2,2n}\,x\cdot e_{2n}=0.
\]
Hence $\delta_{2,2n}=0$, and we obtain $x\cdot x=\delta_{x,2n}e_{2n}$. Finally, the map
$e_1\mapsto e_1$, $e_i\mapsto\sqrt{\delta_{x,2n}}\,e_i$ ($2\le i\le 2n-1$),
$e_{2n}\mapsto\delta_{x,2n}e_{2n}$, $x\mapsto x$ is an automorphism of
$\rr(\lambda_5,\dots,\lambda_{2n-1})$ (Lemma~\ref{lem:aut}(iii)). In the new basis
$x'\cdot x'=\delta_{x,2n}e_{2n}=e'_{2n}$.
\end{proof}

\begin{remark}\label{rem:summary}
Theorems~\ref{thm:cpa-s1}--\ref{thm:cpa-r3} (together with Theorems~\ref{thm:sn2} and
\ref{thm:r22}) show that, except for $\rr(0)$ and $\sfour(\alpha)$ (including $\stwo$), every CPA
structure satisfies $N\cdot R=0$ and $R\cdot R\subseteq Z(N)$, and is determined by a single
parameter $\theta$. In all cases except the structures with $s=1$ on $\sfour(\alpha)$, the CPA
structure is nilpotent, i.e.\ all left multiplications $L_y$ are nilpotent. In particular, every
algebra of the nine families admits nontrivial CPA structures, in contrast with the semisimple case
\cite{BM}.
\end{remark}
\section{Classification up to isomorphism}\label{sec:iso}

Recall from Lemma~\ref{lem:L} that two CPA structures $\cdot$ and $\cdot'$ on $R$ are isomorphic if
and only if $\cdot'=\cdot_\psi$ for some $\psi\in\Aut(R)$, where
$y\cdot_\psi z=\psi(\psi^{-1}(y)\cdot\psi^{-1}(z))$. In particular
$R\cdot_\psi R=\psi(R\cdot R)$, and $L^\psi_y=\psi L_{\psi^{-1}(y)}\psi^{-1}$ is nilpotent if and
only if $L_{\psi^{-1}(y)}$ is. Hence the dimension of $R\cdot R$, the property ``$R\cdot R$ is
contained in a given characteristic ideal'', and the nilpotency of all left multiplications are
invariants of isomorphism classes. The trivial structure is isomorphic only to itself.

\begin{lemma}\label{lem:aut}
Let $s,t\in\C^\times$. The following linear maps, fixing $x$ \textup{(}respectively
$x_1,x_2$\textup{)} and given on the remaining basis vectors, are automorphisms:
\begin{enumerate}
\item[(i)] of $\sone(\beta)$ and of $\snt$: $e_1\mapsto e_1$, $e_i\mapsto te_i$ $(2\le i\le n)$;
\item[(ii)] of $\sthree$: $e_1\mapsto se_1$, $e_i\mapsto s^{i-1}e_i$ $(2\le i\le n)$;
\item[(iii)] of $\rr(\lambda)$, $\rr(\lambda_5,\dots,\lambda_{2n-1})$ and $\rrr$: $e_1\mapsto e_1$,
$e_i\mapsto te_i$ $(2\le i\le 2n-1)$, $e_{2n}\mapsto t^2e_{2n}$;
\item[(iv)] of $\rr(2-n,\varepsilon)$: $e_1\mapsto se_1$, $e_i\mapsto s^{i-n}e_i$ $(2\le i\le 2n-1)$,
$e_{2n}\mapsto se_{2n}$.
\end{enumerate}
Moreover, for every polynomial $p$ with $p(0)\ne0$, the map $\psi_p$ of $\sfour(\alpha)$ given by
$\psi_p(x)=x$, $\psi_p(e_1)=e_1$ and $\psi_p|_V=p(\sigma)$ is an automorphism of $\sfour(\alpha)$, and
so is $\exp(\ad_v)=\id+\ad_v$ for every $v\in V$.
\end{lemma}

\begin{proof}
In (i)--(iv) one checks directly that every bracket of basis vectors is mapped to the bracket of the
images; for instance in (ii), $[se_1,x]=se_1+se_2$ is the image of $e_1+e_2$, and
$[s^{i-1}e_i,se_1]=s^ie_{i+1}$; in (iii), $[te_i,te_{2n+1-i}]=(-1)^it^2e_{2n}$ and $\Theta_\lambda$
commutes with scalar multiplication on $W$; in (iv),
$[s^{i-n}e_i,s^{n+1-i}e_{2n+1-i}]=(-1)^ise_{2n}$ and $[se_1,x]=se_1+\varepsilon se_{2n}$. For
$\psi_p$, the operator $p(\sigma)$ is invertible on $V$ and commutes with $\sigma$ and
$\Theta_\alpha$, so $[\psi_p(v),\psi_p(e_1)]=\sigma p(\sigma)v=\psi_p(\sigma v)$ and
$[\psi_p(v),\psi_p(x)]=\Theta_\alpha p(\sigma)v=\psi_p(\Theta_\alpha v)$, while $[e_1,x]=0$ and
$[V,V]=0$. Finally, $\ad_v(R)\subseteq V$ and $\ad_v(V)=0$, so $\ad_v$ is a derivation with
$\ad_v^2=0$, and $\exp(\ad_v)=\id+\ad_v$ is an (inner) automorphism.
\end{proof}

\begin{theorem}\label{thm:iso-r0}
Let $n\ge3$. Every CPA structure on $\rr(0)$ is isomorphic to exactly one of the following three
structures \textup{(}only nonzero products of basis vectors are listed\textup{)}:
\begin{enumerate}
\item the trivial structure;
\item $x\cdot x=e_{2n}$;
\item $x\cdot x=(2n-3)e_{2n-1}$, $x\cdot e_2=e_2\cdot x=-e_{2n}$.
\end{enumerate}
\end{theorem}

\begin{proof}
By Theorem~\ref{thm:cpa-r1}(b), the CPA structures are the structures $\cdot^{(a,\theta)}$ with
$x\cdot x=(2n-3)ae_{2n-1}+\theta e_{2n}$ and $x\cdot e_2=-ae_{2n}$ (and $e_2\cdot x=x\cdot e_2$), all
other products of basis vectors being zero.

Let $\psi_t$ be the automorphism of Lemma~\ref{lem:aut}(iii). Then
$x\cdot^{(a,\theta)}_{\psi_t}x=\psi_t((2n-3)ae_{2n-1}+\theta e_{2n})=(2n-3)ta\,e_{2n-1}+t^2\theta e_{2n}$
and $x\cdot^{(a,\theta)}_{\psi_t}e_2=\psi_t(x\cdot t^{-1}e_2)=-ta\,e_{2n}$, while the other products
remain zero. Thus $\cdot^{(a,\theta)}_{\psi_t}=\cdot^{(ta,t^2\theta)}$.

Next, $\ad_{e_2}$ is a derivation of $\rr(0)$ with $\ad_{e_2}(x)=[e_2,x]=0$ (because $\lambda=0$),
$\ad_{e_2}(e_1)=e_3$, $\ad_{e_2}(e_{2n-1})=e_{2n}$, and $\ad_{e_2}(e_k)=0$ for $2\le k\le 2n-2$ and
$k=2n$. Since $[e_2,e_3]=0$, we have $\ad_{e_2}^2=0$, so $\chi_r:=\exp(r\ad_{e_2})=\id+r\ad_{e_2}$,
$r\in\C$, is an automorphism with $\chi_r^{\pm1}(x)=x$, $\chi_r^{\pm1}(e_2)=e_2$ and
$\chi_r(e_{2n-1})=e_{2n-1}+re_{2n}$. The structure $\cdot^{(a,\theta)}_{\chi_r}$ is again a CPA
structure, hence equal to some $\cdot^{(a',\theta')}$, and $(a',\theta')$ can be read off from the
products $x\cdot x$ and $x\cdot e_2$. Now
$x\cdot^{(a,\theta)}_{\chi_r}x=\chi_r(x\cdot x)=(2n-3)a(e_{2n-1}+re_{2n})+\theta e_{2n}$ and
$x\cdot^{(a,\theta)}_{\chi_r}e_2=\chi_r(x\cdot e_2)=-ae_{2n}$. Hence
$\cdot^{(a,\theta)}_{\chi_r}=\cdot^{(a,\theta+(2n-3)ar)}$.

If $a\ne0$, we first choose $r=-\theta/((2n-3)a)$ to reach $\cdot^{(a,0)}$ and then $t=a^{-1}$ to
reach $\cdot^{(1,0)}$, which is structure (3). If $a=0\ne\theta$, the automorphism $\psi_t$ with
$t^2=\theta^{-1}$ gives $\cdot^{(0,1)}$, which is structure (2). If $a=\theta=0$ the structure is
trivial.

The three structures are pairwise non-isomorphic: the dimension of $R\cdot R$ is $0$, $1$ and $2$,
respectively.
\end{proof}

\begin{theorem}\label{thm:iso-s4}
Let $n\ge4$ and $\alpha\in\C^{n-3}$ \textup{(}including $\alpha=0$, i.e.\ $\stwo$\textup{)}, and write
$\Theta=\Theta_\alpha$. Every CPA structure on $\sfour(\alpha)$ is isomorphic to exactly one of the
following $n+1$ structures \textup{(}only nonzero products of basis vectors are listed\textup{)}:
\begin{enumerate}
\item the trivial structure;
\item for $2\le m\le n$, the structure $\Phi_m=\cdot_{0,e_m}$:
\[
x\cdot x=\Theta(e_m),\qquad x\cdot e_1=e_{m+1},\qquad e_1\cdot e_1=\Theta^{-1}(e_{m+2}),
\]
where $e_k:=0$ for $k>n$;
\item the non-nilpotent structure $\Psi=\cdot_{1,0}$:
\[
x\cdot v=v\cdot x=-\Theta(v),\qquad e_1\cdot v=v\cdot e_1=-\sigma(v)\qquad(v\in V).
\]
\end{enumerate}
\end{theorem}

\begin{proof}
By Corollary~\ref{cor:uniform}, every CPA structure is $\cdot_{s,u}$ for a unique
$(s,u)\in\{0,1\}\times V$, with $L_y=\ad_{\varphi_{s,u}(y)}$. By Proposition~\ref{prop:phi}, for
$\psi\in\Aut(R)$ the structure $(\cdot_{s,u})_\psi$ is given by $y\mapsto\ad_{\psi\varphi_{s,u}\psi^{-1}(y)}$.
The centre of $R$ is trivial (an element of $Z(R)$ commutes with $x$, hence lies in $\spn\{x,e_1\}$
because $\Theta$ is invertible, and then it is zero since it commutes with $e_2$), so $\ad$ is
injective. Hence $(\cdot_{s,u})_\psi=\cdot_{s',u'}$ if and only if
$\psi\varphi_{s,u}\psi^{-1}=\varphi_{s',u'}$.

\emph{Reduction for $s=1$.} Let $v\in V$ and $\chi=\id+\ad_v$; then $\chi^{-1}=\id-\ad_v$. We have
$\chi^{-1}(x)=x-\Theta(v)$, hence
\[
\chi\varphi_{1,u}\chi^{-1}(x)=\chi\big(x+u+\Theta(v)\big)=x+\Theta(v)+u+\Theta(v)=x+u+2\Theta(v),
\]
and $\chi\varphi_{1,u}\chi^{-1}(w)=\chi(-w)=-w$ for $w\in V$. Therefore
$(\cdot_{1,u})_\chi=\cdot_{1,u+2\Theta(v)}$. Choosing $v=-\tfrac12\Theta^{-1}(u)$ shows that
$\cdot_{1,u}\cong\cdot_{1,0}=\Psi$.

\emph{Reduction for $s=0$, $u\ne0$.} Let $m$ be the smallest index with $u_m\ne0$, where
$u=\sum_ku_ke_k$. Then $u=\sigma^{m-2}q(\sigma)e_2$ for a polynomial $q$ with $q(0)=u_m\ne0$, and
$e_m=\sigma^{m-2}e_2$. Let $p=q^{-1}$ modulo $X^{n-1}$, so that $p(\sigma)q(\sigma)=\id_V$, and let
$\psi_p$ be the automorphism of Lemma~\ref{lem:aut}. Then $\psi_p\varphi_{0,u}\psi_p^{-1}$ vanishes
on $V$ and maps $x$ to $\psi_p(u)=p(\sigma)u=e_m$. Hence $(\cdot_{0,u})_{\psi_p}=\cdot_{0,e_m}=\Phi_m$.
The formulas for $\Phi_m$ follow from Corollary~\ref{cor:uniform}, using $\sigma(e_m)=e_{m+1}$ and
that $\Theta$ commutes with $\sigma$.

\emph{Distinction.} The structure $\Psi$ is not nilpotent ($L_x|_V=-\Theta$ is invertible), whereas
the trivial structure and all $\Phi_m$ are nilpotent by Corollary~\ref{cor:uniform}; so $\Psi$ is
not isomorphic to any other structure in the list. To distinguish the $\Phi_m$, consider the ideals
$V_m=\spn\{e_m,\dots,e_n\}$, $2\le m\le n$. Since $\Theta$ is invertible, $[R,R]=V=V_2$, and
$V_m=N^{m-1}$ for $m\ge3$, where $N^k$ is the lower central series of the nilradical $N$. Hence
every $V_m$ is invariant under all automorphisms of $R$. For $\Phi_m$ we have
$R\cdot R=\spn\{\Theta(e_m),e_{m+1},\Theta^{-1}(e_{m+2})\}$, which is contained in $V_m$ but not in
$V_{m+1}$ (because $\Theta(e_m)\in e_m+V_{m+2}$). Consequently $m=\max\{k:R\cdot R\subseteq V_k\}$ is
an isomorphism invariant, and the structures $\Phi_2,\dots,\Phi_n$ are pairwise non-isomorphic and
nontrivial.
\end{proof}

For the remaining seven families the normal forms of Section~\ref{sec:cpa} already give the
classification.

\begin{corollary}\label{cor:iso-generic}
Let $R$ be one of the algebras $\sone(\beta)$, $\sthree$, $\snt$, $\rr(\lambda)$ with $\lambda\ne0$,
$\rr(2-n,\varepsilon)$, $\rr(\lambda_5,\dots,\lambda_{2n-1})$ or $\rrr$. Then every CPA structure on
$R$ is isomorphic to exactly one of two structures: the trivial one and the nontrivial structure of
Theorem~\ref{thm:cpa-s1}, \ref{thm:cpa-s3}, \ref{thm:sn2}, \ref{thm:cpa-r1}(a), \ref{thm:cpa-r2},
\ref{thm:cpa-r3} or \ref{thm:r22}, respectively.
\end{corollary}

\begin{proof}
In each case the cited theorem shows that every nontrivial CPA structure is, after a change of basis
by an automorphism of $R$ (Lemma~\ref{lem:aut}), equal to the stated one, so all nontrivial structures
are isomorphic to each other. The trivial structure is isomorphic only to itself.
\end{proof}

\section{Conclusion}\label{sec:concl}

We have determined the derivation algebras and all commutative post-Lie algebra structures on the
complex solvable Lie algebras whose nilradical is a naturally graded filiform Lie algebra, and we
have classified these structures up to isomorphism. The results are summarized in the following
table, in which $\dim\Der(R)$ refers to generic values of the parameters (the special values are
indicated in parentheses), the column ``CPA structures'' describes the parameter space of all CPA
structures (for $\sfour(\alpha)$, including $\stwo$, it is the disjoint union of two copies of $V$,
corresponding to $s=0$ and $s=1$ in Corollary~\ref{cor:uniform}), and ``classes'' gives the number
of isomorphism classes.

\begin{center}
\begin{tabular}{@{}llcc@{}}
\toprule
$R$ & $\dim\Der(R)$ & CPA structures & classes\\
\midrule
$\sone(\beta)$ & $n+2$ \quad($n+3$ for $\beta=1$) & $\C$ & $2$\\
$\stwo$ & $2n-1$ & $V\sqcup V$ & $n+1$\\
$\sthree$ & $n+2$ & $\C$ & $2$\\
$\sfour(\alpha)$, $\alpha\ne0$ & $2n-2$ & $V\sqcup V$ & $n+1$\\
$\snt$ & $n+2$ & $\C$ & $2$\\
$\rr(\lambda)$, $\lambda\ne0$ & $2n+2$ \quad($2n+3$ for $\lambda=2-n$) & $\C$ & $2$\\
$\rr(0)$ & $2n+2$ & $\C^2$ & $3$\\
$\rr(2-n,\varepsilon)$ & $2n+2$ & $\C$ & $2$\\
$\rr(\lambda_5,\dots,\lambda_{2n-1})$ & $3n-1$ \quad($3n$ for $\lambda=0$) & $\C$ & $2$\\
$\rrr$ & $2n+2$ & $\C$ & $2$\\
\bottomrule
\end{tabular}
\end{center}

Our results show that the presence of a large torus acting diagonally on the nilradical severely
restricts the CPA structures: whenever the torus acts with ``generic'' weights, the CPA structures
are concentrated on the torus and take values in the one-dimensional centre of the nilradical. The
two exceptional phenomena occur at degenerate weights: for $\rr(0)$ the generator $e_2$ has weight
zero, and for $\sfour(\alpha)$ the element $e_1$ has weight zero and the algebra splits as an
abelian-by-abelian semidirect product $\spn\{x,e_1\}\ltimes V$, which by Corollary~\ref{cor:av}
always carries a non-nilpotent CPA structure. A degenerate weight alone does not suffice: in
$\sone(0)$ the generator $e_2$ has weight zero and in $\rr(0,\dots,0)$ the generator $e_1$ has weight
zero, but these algebras carry only the generic one-parameter family; in the second case
$\spn\{e_2,\dots,e_{2n}\}$ is not abelian, so Corollary~\ref{cor:av} does not apply.

It would be interesting to extend these results in several directions: to solvable Lie algebras
whose nilradical is an arbitrary (not necessarily naturally graded) filiform Lie algebra, or a
quasi-filiform Lie algebra; to post-Lie algebra structures on pairs $(\g,\mathfrak{n})$ where $\g$
is one of the algebras considered here, which by the results of \cite{BD16} are closely related to
derivations and generalized derivations \cite{LL}; and to the corresponding questions over fields of
positive characteristic.

\end{document}